\documentclass[a4paper,12pt,reqno]{amsart}
\usepackage{amssymb,amsthm}
\usepackage{ifthen}
\usepackage{graphicx}
\usepackage{float}
\usepackage{tcolorbox}
\usepackage{xcolor}
\usepackage{diagbox}
\usepackage{mathrsfs}
\usepackage{amsmath}
\usepackage{hyperref} 
\hypersetup{
colorlinks=true,
linkcolor=blue,   
urlcolor=blue,    
citecolor=blue    
} 
\allowdisplaybreaks

\theoremstyle{plain}

\newtheorem{thm}{Theorem}[section]
\newtheorem*{thm*}{Theorem}

\numberwithin{equation}{section}

\numberwithin{subcase}{case}

\newtheorem{lem}{Lemma}[section]
\newtheorem{prop}{Proposition}[section]

\newtheorem{example}{Example}[section]
\newtheorem{defn}{Definition}[section]

\theoremstyle{definition}
\newcounter {own}
\def\theown {\thesection  .\arabic{own}}

{\qed\bigskip}

\newcounter{alphabet}

\newcounter{minutes}
\divide\time by 60
\newcounter{hours}
\multiply\time by 60 \addtocounter{minutes}{-\time}

\begin{document}
\bibliographystyle{amsplain}
\title{Biorthogonal linear canonical wavelets and their analytical properties in the generalized Sobolev type spaces}


\author{Akhilesh Prasad}
\author{Raj Kumar}
\address{Akhilesh Prasad, Department of Mathematics and Computing, Indian Institute of Technology (Indian School of Mines), Dhanbad-826004, India.}
\email{aprasad@iitism.ac.in
}
\address{Raj Kumar, Department of Mathematics and Computing, Indian Institute of Technology (Indian School of Mines), Dhanbad-826004, India.}
\email{raj.math1807@gmail.com}

\date{}


\maketitle
\pagestyle{myheadings}
\markboth{Akhilesh Prasad and Raj Kumar}{Biorthogonal Wavelets}

\begin{abstract}
Biorthogonal wavelets provide a flexible framework that enables  perfect reconstruction simultaneously, overcoming key limitations of orthogonal wavelet systems. This work develops biorthogonal linear canonical wavelet systems and establishes several fundamental theoretical results in the generalized Sobolev-type space 
$H_{\mathcal{W}}^{\omega, A}(\mathbb{R})$. In addition, key analytical properties are investigated, and illustrative example is presented in which suitable admissible functions are chosen and the corresponding biorthogonal functions are constructed. Furthermore, it is shown that the resulting linear canonical wavelet system constitutes a frame for the underlying generalized Sobolev-type spaces.
\end{abstract}

\section{Introduction}

The Fourier transform (FT) \cite{fourier} analyzes a signal by converting it from the time domain to the frequency domain, representing it as a sum of sinusoidal components. While the FT provides complete frequency information, it loses time-localized structure, making it less suitable for non-stationary signals. The fractional Fourier transform (FrFT) \cite{fractional} extends the FT by introducing a rotation angle in the time-frequency plane, but its flexibility remains limited for complex signal behaviors. The linear canonical transform (LCT) \cite{linear, LCT}, a broader four-parameter family of transforms, generalizes both the FT and the FrFT and offers additional degrees of freedom for more adaptive signal representations. This flexibility makes the LCT suitable for applications such as signal separation, watermarking, and filter design.

 Wavelet analysis emerged in the mid-1980s, motivated by the need for more sensitive seismic signal analysis than Fourier methods could 
 provide. The Fourier transform cannot localize transients within a signal, while windowed Fourier 
 analysis uses a fixed window size, which restricts the detection of both fine and coarse structures. Wavelet 
 theory overcomes these limitations by employing variable-scale analysis, making it more effective for non-stationary signals 
 \cite{wavelet, wavelet2}. The wavelet transform (WT) has found applications in optics and signal processing \cite{signal}, theoretical 
 physics \cite{physics}, and pure mathematics \cite{pure}, and is generally categorized into the continuous wavelet 
 transform (CWT) and the discrete wavelet transform (DWT) \cite{10lectures}. However, the WT cannot fully capture the structural 
 variations that appear in systems modeled through the LCT, especially for chirped signals or optical systems. The LCT offers greater 
 flexibility, but its global kernel cannot represent localized, time-varying features, and the short-time LCT is limited by its fixed window size. The linear 
 canonical wavelet transform (LCWT) addresses these limitations by introducing a scale-adaptive window within the LCT domain, while preserving the multiresolution properties of wavelets.
 
In recent years, many studies have focused on the LCWT.  
{Both the continuous and discrete forms of the LCWT were investigated in \cite{discretelcwt}, with the aim of reducing redundancy in the discrete setting.} {There, a fast algorithm for the discrete orthogonal 
LCWT was also introduced} using a two-channel orthonormal mirror filter 
bank based on the LCT.  {A multiresolution analysis (MRA) for the LCWT, based on the sampling theorem for band-limited signals, was defined in \cite{MRALCT}, together with a method for constructing orthogonal linear canonical wavelets.} In addition,  new uncertainty inequalities {for the LCWT were established in} \cite{uncertanity}.  {Since the $L^{2}(\mathbb{R})$ norm alone does not measure the smoothness needed in many applications, especially in differential equations, the LCWT was extended in \cite{Ansari} to generalized Sobolev and weighted Sobolev spaces.} More recently, the MRA  {associated with the LCWT was} developed in generalized Sobolev spaces, including the construction of orthonormal wavelets \cite{Raj Kumar}. {Motivated by these works, we extend the constructions of \cite{Bastin, Pandey, orthonormal} to biorthogonal linear canonical wavelets in the generalized Sobolev-type space $H_{\mathcal{W}}^{\omega,A}(\mathbb{R})$.} 

{The main contributions of this paper are as follows:}
\begin{itemize}
\item {Defining biorthogonal linear canonical wavelets in the generalized Sobolev-type space $H_{\mathcal{W}}^{\omega,A}(\mathbb{R})$.}
\item {Establishing a necessary and sufficient condition for the biorthogonality of two families of scaling functions, and studying the convergence of the associated projection operators.}
\item  {Developing a method for constructing the dual scaling function and the corresponding biorthogonal linear canonical wavelets, and illustrating the construction of the dual scaling function in closed form for the hat function.}
\item {Obtaining sufficient conditions under which the linear canonical wavelet systems form frames for $H_{\mathcal{W}}^{\omega,A}(\mathbb{R})$.}
\end{itemize}
The paper is organized as follows, Section~2, presents preliminary results on the LCT
and the generalized Sobolev type space. Section~3, introduces the concepts of Riesz 
bases and frames, along with the conditions imposed on the spectral function 
$\sigma_{\phi,A}(u)$. 
In Section~4, establish a theorem that specifies the conditions under which 
two families of scaling functions become biorthogonal, and we further define the 
associated projection operator and analyze its convergence properties. 
Section~5, explains the construction of biorthogonal linear canonical wavelets and describes their fundamental properties, supported by an illustrative example. 
Section~6, identifies the frame bounds $A$ and $B$ for which the linear canonical wavelet forms a frame. Section~7, includes several potential applications of the proposed LCWT in generalized Sobolev-type spaces, such as signal representation, phase-space analysis, and denoising with feature extraction.
Section~8, contains the appendixes.

\section{Preliminaries}  

In this section, we recall some fundamental concepts and analytical techniques that will be used throughout the paper. We begin by reviewing the LCT and the LCWT, which provide the analytical foundation for our work. Subsequently, we introduce the framework of generalized Sobolev spaces, which offers a rigorous functional setting for studying the properties and extensions of these transforms.

\begin{defn}
The LCT is an integral transform \cite{LCT, Continuous} characterized by 
four real  parameters $a, b, c, d$ satisfying the determinant condition 
$ad - bc = 1$. For any function $f \in L^{1}(\mathbb{R})$, the LCT of $f$, 
denoted by $L_{A}f$, is defined as
\begin{equation}\label{eqLCT}
(L_A f)(\mathsf{u}) = \int_{-\infty}^{\infty} K_A(\mathsf{u}, t) f(t) \, dt, 
\end{equation} 
where $K_{A}(\mathsf{u}, t)$ denotes the kernel of the transform and defined as 
\begin{equation}
K_A(\mathsf{u}, t) = 
\begin{cases} 
\frac{1}{\sqrt{2\pi i b}} e^{i \left( \frac{a}{2b} t^2 -\frac{\mathsf{u}}{b} t + \frac{d}{2b} \mathsf{u}^2 \right)} & \text{if } b \neq 0 \\
\frac{1}{\sqrt{|a|}} e^{i \left( \frac{c}{2a} \right) \mathsf{u}^2} \delta \left( t - \frac{\mathsf{u}}{a} \right) & \text{if } b = 0, a \neq 0
\end{cases}  
\end{equation} 
\end{defn} 

The LCT possesses a fundamental group composition
property, namely $L_{AB} = L_A L_B$, together with the invertibility relation 
$L_{A^{-1}} = L_A^{-1}$. The inverse transform can be written as
\begin{equation}
f(t) = (L_{A^{-1}} f)(t)
      = \int_{-\infty}^{\infty} K_{A^{-1}}(t,\mathsf{u})\, (L_A f)(\mathsf{u})\, d\mathsf{u} .
\end{equation}

For clarity in notation, the parameter matrix $A$ is expressed in terms of its 
entries as $(a, b, c, d)$. 
Throughout this work, we assume that $a,b,c,d\in\mathbb{R}$ with $b>0$. 

A variety of well-known integral transforms with exponential kernels arise as 
special cases of the LCT by selecting appropriate parameter values for $A$. 
For example, choosing $(a, b, c, d) = (\cos\theta, \sin\theta, -\sin\theta, \cos\theta)$ with $0<\theta<\pi$ 
yields the FrFT, while the choice $(0, 1, -1, 0)$ 
recovers the classical FT.

\begin{defn}
The LCWT of a function $f(t)$ with a real matrix parameter $A$ is defined as \cite{MRALCT}   

\begin{equation}
 W_{\psi}^A[x](\alpha,\beta) 
= \int_{-\infty}^{\infty} x(t)\, \overline{\psi_{\alpha,\beta,A}(t)} \, dt ,
\end{equation}

which can be expressed as  

\begin{equation}
W_{\psi}^A[x](\alpha,\beta) 
= \frac{1}{\sqrt{\alpha}} \int_{-\infty}^{\infty} 
x(t)\, \overline{\psi\!\left(\frac{t-\beta}{\alpha}\right)} 
\, e^{i\frac{a}{2b}(t^2-\beta^2)} \,dt .
\end{equation}

Here, the analyzing wavelet $\psi_{\alpha,\beta,A}(t)$ is given by  
\begin{equation}
\psi_{\alpha,\beta,A}(t) 
= \frac{1}{\sqrt{\alpha}} \, 
\psi\!\left(\frac{t-\beta}{\alpha}\right) 
e^{-i\frac{a}{2b}(t^2-\beta^2)}, 
\quad \alpha \in \mathbb{R}^+, \, \beta \in \mathbb{R},
\end{equation}
where $\psi\!\left(\tfrac{t-\beta}{\alpha}\right)$ denotes the continuous wavelet function.
\end{defn}

Having established the preliminaries of the LCT and the LCWT, we now proceed to introduce the framework of generalized Sobolev type spaces. We begin by considering the assumptions on the  function $\omega$. 
Let $\omega$ be a continuous real valued function on $\mathbb{R}$ according to \cite{orthonormalwavelet,pat}, which satisfies
\begin{eqnarray} 
&(i)& 0 = \omega(0) \leq \omega(\mathsf{u} + \xi) \leq \omega(\mathsf{u}) + \omega(\xi), \quad \mathsf{u}, \xi \in \mathbb{R},\label{eqg1} \\ 
&(ii)&  \int_{-\infty}^{\infty} \frac{\omega(\mathsf{u})}{(1 + |\mathsf{u}|^2)} \, d\mathsf{u} < \infty, \label{eqg2} \\ 
&(iii)& \omega(\mathsf{u}) \geq k_1 + k_2 \log(1 + |\mathsf{u}|), \quad k_2 > 0, \, k_1 \in \mathbb{R}. \label{eqg3}  
\end{eqnarray}

Let $\mathcal{M}$ denote the class of functions under consideration. 
We further define the subset $\mathcal{M}_{c} \subset \mathcal{M}$ to consist of all functions $\omega \in \mathcal{M}$ that satisfy $\omega(\mathsf{u}) = \Lambda(|\mathsf{u}|), $
where $\Lambda$ is a concave function defined on the interval $[0, \infty)$.  
\begin{defn}
Following the framework of \cite{Ansari}, we define the space $S_\omega^A$ as the set of all functions $\varphi \in L^1(\mathbb{R}) \cap C^\infty(\mathbb{R})$ for which $L_A(\varphi) \in C^\infty(\mathbb{R})$ and such that, for all $q \in \mathbb{N}_0$ and $\lambda \geq 0$,
\begin{eqnarray}
\|\varphi\|_{q,\lambda,A} &=& \sup_{t \in \mathbb{R}} e^{\lambda \omega(t)} \left| \Delta_t^q \varphi(t) \right| < \infty, \\
\|L_A(\varphi)\|_{q,\lambda,A} &=&  \sup_{\mathsf{u} \in \mathbb{R}} e^{\lambda \omega(\mathsf{u})} \left| \Delta_{\mathsf{u}}^q L_A(\varphi)(\mathsf{u}) \right| < \infty.
\end{eqnarray}
The operator $\Delta_t = -(\frac{d}{dt} + i\frac{a}{b}t)$ and its powers are defined as in \cite{Ansari}, with $\Delta_t^q = (-1)^q \sum_{r=0}^q P_r^q(t) D_t^{q-r}$, where $P_r^q$ are polynomials with $P_0^q = 1$.
\end{defn} 
We define the dual space of $S_\omega^A$, denoted by $(S_\omega^A)'$, as the space of all continuous linear functionals on $S_\omega^A$. The elements of $(S_\omega^A)'$ are called generalized ultra-distributions.
\begin{defn}
The test function space $D_\omega^A$ consists of all compactly supported functions $\varphi \in L^1(\mathbb{R})$ such that
\begin{equation}
\|\varphi\|_{\lambda, A} = \int_{\mathbb{R}} |(L_A\varphi)(\mathsf{u})|  e^{\lambda \omega(\mathsf{u})}  d\mathsf{u} < \infty, \label{eqtestfunction}
\end{equation}
for every $\lambda > 0$.
\end{defn} 
Now, let $\mathcal{W}$ be a continuous positive function on $\mathbb{R}$ satisfying the following properties, there exist constants $\lambda > 0$ and $\mathcal{C}, \mathcal{D}, \mathcal{E} > 0$ such that for all $\mathsf{u}, \xi \in \mathbb{R}$ and for all $t \in \mathbb{R}$ with $|t| < 1$,
\begin{equation}
\mathcal{W}(\mathsf{u}) \leq \mathcal{C} e^{\lambda \omega(\mathsf{u})}, \quad \mathcal{W}(\mathsf{u} + \xi) < \mathcal{D}[\mathcal{W}(\mathsf{u}) + \mathcal{W}(\xi)], \quad \mathcal{W}(t \mathsf{u}) < \mathcal{E} \mathcal{W}(\mathsf{u}). \label{eqweight}
\end{equation}
\begin{defn}
We define the generalized Sobolev type space associated with the weight $\mathcal{W}$ and the operator $L_A$ as
\[
H_\mathcal{W}^{\omega,A}(\mathbb{R}) = \left\{ f \in (S_\omega^A)' : \int_{\mathbb{R}} |(L_A f)(\mathsf{u})|^2 \mathcal{W}(\mathsf{u})  d\mathsf{u} < \infty \right\}.
\]
For $f, g \in H_\mathcal{W}^{\omega,A}(\mathbb{R})$, we define

\begin{eqnarray}
\langle f, g \rangle_{\mathcal{W}, A} &=& \int_{\mathbb{R}} (L_A f)(\mathsf{u}) \overline{(L_A g)(\mathsf{u})}  \mathcal{W}(\mathsf{u})  d\mathsf{u}, \\
\| f \|_{\mathcal{W}, A} &=& \left( \int_{\mathbb{R}} |(L_A f)(\mathsf{u})|^2 \mathcal{W}(\mathsf{u})  d\mathsf{u} \right)^{1/2}.
\end{eqnarray}
\end{defn}
When the weight function is chosen as 
$\mathcal{W}(\mathsf{u}) = \left(1 + \left|\frac{\mathsf{u}}{b}\right|^2\right)^{s/2}$ \cite{Jain}, the generalized Sobolev type space $H_{\mathcal{W}}^ {\omega,A}(\mathbb{R})$  reduces to the Sobolev-type space $H^{s, A}(\mathbb{R})$ \cite{ Ansari}  and for matrix $A=(0, 1, -1, 0)$, it reduce to standard Sobolev space $H^{s}(\mathbb{R})$ \cite{Distribution}. 

\begin{defn}
Let $\mathbb{T} = [0,2\pi b]$. The space $L^2(\mathbb{T})$ consists of all $2\pi b$-periodic measurable functions $f$ such that
\[
\|f\|_{L^2(\mathbb{T})}
= \left(  \int_{0}^{2\pi b} |f(\mathsf{u})|^2 \, d\mathsf{u} \right)^{1/2}
< \infty.
\]
The associated inner product on $L^2(\mathbb{T})$ is defined by
\[
\langle f, g \rangle_{L^2(\mathbb{T})}
=  \int_{0}^{2\pi b} f(\mathsf{u})\overline{g(\mathsf{u})} \, d\xi.
\]
\end{defn}

\section{Characterization of Riesz Basis in $H_{\mathcal{W}}^{\omega,A}(\mathbb{R})$}  

In this section, we introduce the concepts of the Riesz basis and frame in the generalized Sobolev space $H_{\mathcal{W}}^{\omega,A}(\mathbb{R})$. 
We investigate the conditions, in terms of the spectral function $\sigma_{\phi,A}(\mathsf{u})$, under which the family $\{\phi_{j,k,A}\}$ forms a Riesz basis generated by a function $\phi \in H_{\mathcal{W}}^{\omega,A}(\mathbb{R})$. 
Before proceeding to the main results, we recall certain fundamental definitions and preliminary notions required in this section. Thus, 

\begin{defn}
A sequence of functions $(h_k)_{k \in \mathbb{Z}}$ is said to form a Riesz basis for the space $H^{\omega,A}_\mathcal{W}(\mathbb{R})$ if:
\begin{enumerate} 
\item  The space $H^{\omega,A}_\mathcal{W}(\mathbb{R})$ coincides with the closure of the linear span of the sequence $(f_k)_{k \in \mathbb{Z}}$.
\item Satisfy Riesz condition which as, there exist positive constants $\mathcal{A}$ and $\mathcal{B}$ such that for every sequence 
$(\alpha_k)_{k \in \mathbb{Z}} \in \ell^2(\mathbb{Z})$, we have
\begin{equation}\label{eq3.1}
\mathcal{A}^2 \sum_{k=-\infty}^\infty |\alpha_k|^2 
\leq 
\Big\| \sum_{k=-\infty}^\infty \alpha_k h_k \Big\|_{\mathcal{W},A}^2 
\leq 
\mathcal{B}^2 \sum_{k=-\infty}^\infty |\alpha_k|^2.
\end{equation} 
The constants $\mathcal{A}$ and $\mathcal{B}$ are referred to as the Riesz bound of the sequence.
\end{enumerate} 
\end{defn}

\begin{defn}
A sequence  $(h_k)_{k \in \mathbb{Z}}$ is said to satisfy the 
\textit{pre-Riesz condition} if there exists a constant $\mathcal{B} > 0$ such that, 
for every sequence $(\alpha_k)_{k \in \mathbb{Z}} \in \ell^2(\mathbb{Z})$, we have
\begin{equation*}
\Big\| \sum_{k=-\infty}^\infty \alpha_k h_k \Big\|_{\mathcal{W},A} 
\leq 
\mathcal{B}^2 \sum_{k=-\infty}^\infty |\alpha_k|^2.
\end{equation*}
The constant $\mathcal{B}$ is referred to as the bound of the family $(h_k)_{k \in \mathbb{Z}}$.    
\end{defn} 
With the help of this definition, we proceed to develop a general construction.
Let $h\in H^{\omega,A}_
\mathcal{W}(\mathbb{R})$ then 
\begin{equation*}
\left\| \sum_{k=-\infty}^\infty \langle h, h_k \rangle \, h_k \right\|_{\mathcal{W},A}^2 \leq \mathcal{B}^2 \sum_{k=-\infty}^\infty | \langle h, h_k \rangle |^2. 
\end{equation*}
Now, 
\begin{eqnarray*}
\sum_{k=-\infty}^\infty | \langle h, h_k \rangle_{\mathcal{W},A}| &=& \sum_{k=-\infty}^\infty \langle h, h_k \rangle_{\mathcal{W},A} \langle h_k, h \rangle_{\mathcal{W},A} \\ 
&=& \left\langle h,\sum_{k=-\infty}^\infty \langle h, h_k \rangle_{\mathcal{W},A} h_k \right\rangle_{\mathcal{W},A} 
\end{eqnarray*}
Apply Cauchy–Schwarz inequality, get
\begin{equation}
\sum_{k=-\infty}^\infty | \langle h, h_k \rangle_{\mathcal{W},A} |^2 \leq \mathcal{B} ~ \| h \|_{\mathcal{W},A} \left({\sum_{k=-\infty}^\infty | \langle h, h_k \rangle_{\mathcal{W},A} | } \right)^{\frac{1}{2}}.    
\end{equation}
Let $\{ g_k \}$ be another sequence satisfying the pre-Riesz condition with bound $\mathcal{B'}$. Then the operator  
$P:H^{\omega,A}_\mathcal{W}(\mathbb{R}) \rightarrow H^{\omega,A}_\mathcal{W}(\mathbb{R})$ defined as 
\begin{equation*}
P(h) = \sum_{k=1}^{\infty} \langle h, g_k \rangle_{\mathcal{W},A} h_k 
\end{equation*}
is well defined, linear and continuous. And 
\begin{eqnarray}\label{normP} 
\| P \|_{\mathcal{W},A} &=& \sup_{\| g\|, \|h\|\leq 1} | \langle Ph, g \rangle_{\mathcal{W},A} | \notag \\
&=& \sup_{\| g\|, \|h\|\leq 1} \left| \sum_{k=-\infty}^\infty \langle h_k,g \rangle_{\mathcal{W},A}
\langle h, g_k  \rangle_{\mathcal{W},A} \right| \notag \\
&\leq& \sup_{\| g\|, \|h\|\leq 1} \left({\sum_{k=1}^{\infty} | \langle g_k, h \rangle_{\mathcal{W},A}|^2} \right)^{\frac{1}{2}} \left({\sum_{k=1}^{\infty} | \langle g, h_k \rangle_{\mathcal{W},A}}|^2 \right)^{\frac{1}{2}} \notag \\
&\leq& \mathcal{B}\mathcal{B'}.
\end{eqnarray}
\begin{defn}
A sequence  $(h_k)_{k \in \mathbb{Z}} \subset H^{\omega,A}_\mathcal{W}(\mathbb{R})$ 
is called a frame for $H^{\omega,A}_\mathcal{W}(\mathbb{R})$ if there exist constants 
$\mathcal{A}, \mathcal{B} > 0$ such that for every $h \in H^{\omega,A}_\mathcal{W}(\mathbb{R})$, we have
\begin{equation}\label{eq3.2}
\mathcal{A}^2 \|h\|_{\mathcal{W},A}^2 
\leq 
\sum_{k=-\infty}^\infty |\langle h, h_k \rangle_{\mathcal{W},A}|^2 
\leq 
\mathcal{B}^2 \|h\|_{\mathcal{W},A}^2.
\end{equation}
The constants $\mathcal{A}$ and $\mathcal{B}$ are called the frame bounds. 
Every Riesz basis is a frame with the same bounds. Conversely, a frame is a Riesz basis if the sequence
$(h_k)_{k\in\mathbb{Z}}$ is $\ell^2$-linearly independent. 
\end{defn}

\begin{prop}
Let the family $\left\{\phi_{j,k,A}(t) = 2^{j/2}\phi(2^j t - k)\, 
e^{-\,i\frac{a}{2b}\left(t^2 - \left(\frac{k}{2^j}\right)^2\right)} : j, k \in \mathbb{Z}\right\} $ of $\phi \in H_{\mathcal{W}}^{\omega,A}(\mathbb{R})$,  forms a Riesz basis for the closed subspace $V_j \subset H_{\mathcal{W}}^{\omega,A}(\mathbb{R})$, in particular there exist constants $\mathcal{A}_j, \mathcal{B}_j$ satisfying $0 < \mathcal{A}_j \leq \mathcal{B}_j < \infty$, independent of 
$\alpha = (\alpha_k)_{k \in \mathbb{Z}} \in \ell^2(\mathbb{Z})$, such that
\begin{equation} \label{eq3.3}
\mathcal{A}_j^2 \sum_{k=-\infty}^{\infty} |\alpha_k|^2 
\;\leq\;
\left\| \sum_{k=-\infty}^{\infty} \alpha_k g_k \right\|_{\mathcal{W},A}^2
\;\leq\;
\mathcal{B}_j^2 \sum_{k=-\infty}^{\infty} |\alpha_k|^2.
\end{equation}
Define
\begin{equation}
\sigma_{\phi,A}^2(\mathsf{u}) 
= \sum_{k=-\infty}^\infty 
\mathcal{W} \big(2^j(\mathsf{u} + 2\pi b k)\big)
\left|
L_A\!\left(e^{-i\frac{a}{2b}t^2}\phi\right)
(\mathsf{u} + 2\pi bk)
\right|^2.
\end{equation}
Then the following inequality holds:
\begin{equation}\label{3.4}
\mathcal{A}_j^2 \;\leq\; \sigma_{\phi,A}^2(\mathsf{u}) \;\leq\; \mathcal{B}_j^2,
\end{equation}
for almost every $\mathsf{u} \in \mathbb{R}$.

\begin{proof}
To establish the stated inequality, we first verify that the function 
\[
\sigma_{\phi,A}^2(\mathsf{u})
= \sum_{k=-\infty}^\infty \mathcal{W}(2^j(\mathsf{u} + 2\pi bk))\,|L_A(e^{-i\frac{a}{2b}t^2}{\phi})(\mathsf{u} + 2\pi bk)|^2
\]
is well-defined. 
In particular, we show that the above series converges almost everywhere and defines a 
locally integrable $2\pi b$-periodic function on $\mathbb{R}$. 
 Therefore, let $ K \in \mathbb{N}_0 $, by using \eqref{eqweight} we have 
\begin{eqnarray*}
&&\sum_{k=-K}^{K} \int_{0}^{2\pi b} \mathcal{W} \left(2^j (\mathsf{u} + 2\pi bk)\right)\left| L_A(e^{-i\frac{a}{2b}t^2}\phi) (\mathsf{u}+ 2\pi bk)\right|^2 \, d\mathsf{u} \\ 
&&\leq \sum_{k=-\infty}^\infty \int_{0}^{2\pi b} \mathcal{W} \left(2^j (\mathsf{u} + 2\pi bk)\right)\left| L_A(e^{-i\frac{a}{2b}t^2}\phi) (\mathsf{u}+ 2\pi bk)\right|^2 \, d\mathsf{u} \\
&&\leq D \int_{-\infty}^{\infty} \mathcal{W}(\mathsf{u}) \left| L_A(e^{-i\frac{a}{2b}t^2}\phi) (\mathsf{u})\right|^2 \, d\mathsf{u} < \infty. 
\end{eqnarray*} 
Let 
\begin{equation}
S_c = \sum_{k=-\infty}^\infty c_k \, \phi_{j,k,A}, 
\end{equation} 
then, by applying the LCT on both sides, we obtain
\begin{eqnarray}
(L_AS_c)(2^j\mathsf{u}) &=& L_A\left(e^{-i\frac{a}{2b}t^2}\phi\right)(\mathsf{u})e^{i\frac{d}{2b}(2^{2j}-1)\mathsf{u}^2} \sum_{k=-\infty}^\infty c_ke^{i\frac{d}{2b}(\frac{k}{2^j})^2-i\frac{k}{b}\mathsf{u}} \\
&=& \theta_{\alpha,A}(\mathsf{u}) L_A\left(e^{-i\frac{a}{2b}t^2}\phi\right)(\mathsf{u}), 
\end{eqnarray}
where $ \theta_{\alpha,A}(\mathsf{u}) = e^{i\frac{d}{2b}(2^{2j}-1)\mathsf{u}^2} \sum_{k=-\infty}^\infty c_ke^{i\frac{d}{2b}(\frac{k}{2^j})^2-i\frac{k}{b}\mathsf{u} }$
and
\begin{eqnarray*}    
\|\theta_{\alpha,A}(\mathsf{u})\|^2_{L^2(\mathbb{T})} 
&=&  \int_0^{2\pi b} |\theta_{\alpha,A}(\mathsf{u})|^2 \, d\mathsf{u} \\
&=& \int_0^{2\pi b} \left| \sum_{k=-\infty}^\infty c_k e^{i\frac{d}{2b}\left(\frac{k}{2^j}\right)^2-i\frac{k}{b}\mathsf{u}}   \right|^2\, d\mathsf{u} \\ 
&=& 2\pi b \sum_{k=-\infty}^\infty |c_k|^2 \\
&=& \sum_{k=-\infty}^{\infty} | c_{k,A} |^2
\end{eqnarray*}

Now, expressing the norm in the LCT domain, we obtain
\begin{eqnarray}
 \left\| \sum_{k=-\infty}^\infty c_k \, \phi_{j,k,A} \right\|^2_{\mathcal{W},A} &=& \int_{-\infty}^{\infty} \mathcal{W}(\mathsf{u}) 
\left| \sum_{k=-\infty}^\infty c_k \, L_A \big(\phi_{j,k,A}\big) \right|^2 d\mathsf{u} \notag \\
&=& \int_{-\infty}^{\infty} \mathcal{W}(2^j\mathsf{u}) 
\left|\theta_{\alpha,A}(\mathsf{u})\right|^2 \left|L_A( e^{-i\frac{a}{2b}t^2}\phi)(\mathsf{u})\right|^2 \,d\mathsf{u} \notag \\ 
&=& \int_0^{2\pi b} \left|\theta_{\alpha,A}(\mathsf{u})\right|^2 \left( \sum_{k=-\infty}^\infty \left|L_A (e^{-i\frac{a}{2b}t^2}\phi)(\mathsf{u}+2\pi bk)\right|^2 \right. \notag \\ 
&\times& \left. \mathcal{W}(2^j(\mathsf{u}+2\pi bk)) \right) d\mathsf{u}\notag \\ 
&=& \int_0^{2\pi b} \left|\theta_{\alpha,A}(\mathsf{u})\right|^2 \sigma_{\phi,A}^2 (\mathsf{u}) \, d\mathsf{u} \notag \\
&=&  \|\theta_{\alpha,A}(\mathsf{u}) \, \sigma_{\phi,A}(\mathsf{u})\|^2_{L^2(\mathbb{T})}.
\end{eqnarray}

Consequently, by applying equation \eqref{eq3.3}, the following inequality holds:
\begin{equation}\label{eq3.6}
  \mathcal{A}_j^2 \, \|\theta_{\alpha,A}(\mathsf{u})\|^2_{L^2(\mathbb{T})}
\leq \|\theta_{\alpha,A}(\mathsf{u}) \, \sigma_\phi(\mathsf{u})\|^2_{L^2(\mathbb{T})}
\leq \mathcal{B}_j^2 \, \|\theta_{\alpha,A}(\mathsf{u})\|^2_{L^2(\mathbb{T})}.  
\end{equation}
Consider any fix $\eta \in \mathbb{T}$, choose
\begin{equation}\label{eq9.10}
 \theta_{\alpha,A}(\mathsf{u}) = \frac{1}{\sqrt{2\pi mb}} e^{-i\frac{a}{2b}(\eta^2-\mathsf{u}^2)} \sum_{k=0}^{m-1} e^{i\frac{k}{b}(\eta - \mathsf{u} )}.   
\end{equation}
Therefore by \cite{Pandey}, we can write  \eqref{eq9.10} as
\begin{equation}
|\theta_{\alpha,A}(\mathsf{u})|^2 = \frac{1}{2m\pi b} 
\left( \frac{\sin\left( \frac{m}{2b} (\eta - \mathsf{u} ) \right)}{\sin\left( \frac{1}{2b} (\eta - \mathsf{u} ) \right)} \right)^2,
\end{equation}
and we suppose 
\begin{equation*}
 \frac{1}{2m\pi b} 
\left( \frac{\sin\left( \frac{m}{2b} (\eta - \mathsf{u} ) \right)}{\sin\left( \frac{1}{2b} (\eta - \mathsf{u}) \right)} \right)^2 = K_{m,A}(\eta - \mathsf{u}).   
\end{equation*} 
Since here, $\|\theta_{\alpha,A}(\mathsf{u})\|_{L^2(\mathbb{T})} = 1$, then \eqref{eq3.6} becomes
\begin{equation}
A_j^2 
\leq \|\theta_{\alpha,A}(\mathsf{u}) \, \sigma_{\phi,A}(\mathsf{u})\|^2_{L^2 (\mathbb{T})}
\leq B_j^2.  
\end{equation}
 
This may also be represented as 
\begin{equation}
A_j^2 \leq  \int_0^{2\pi b} K_{m,A}(\eta - \mathsf{u}) \, \sigma_{\phi,A}^2(\mathsf{u}) \, d\mathsf{u} \leq B_j^2.   
\end{equation}
Thus 
\begin{equation}\label{eq3.10}
A_j^2 \leq (K_{m,A} * \sigma_{\phi,A}^2)(\eta) \leq B_j^2.  
\end{equation}
Now from appendix (I),  we have 
\begin{equation*}
(K_{m,A} * \sigma_{\phi,A}^2)(\eta) \longrightarrow \sigma_{\phi,A}^2(\eta) \quad \text{as } m \to \infty \text{ for a.e. } \eta \in \mathbb{T}. 
\end{equation*}
Taking the limit $m \to \infty$ in equation \eqref{eq3.10} yields
\begin{equation*}
A_j^2 \le \sigma_{\phi,A}^2(\eta) \le B_j^2, \quad \text{for almost every } \eta \in \mathbb{T}.  
 \end{equation*} 
Using the fact that $\sigma_{\phi,A}$ is $2\pi b$-periodic, we arrive at the stated inequality \eqref{3.4}.
\end{proof} 
\end{prop}
\section{Foundations of Biorthogonal Linear Canonical  Systems in Multiresolution Structure} 

In this section, we present the basic theoretical framework necessary for constructing biorthogonal wavelets in the generalized Sobolev type space. 
First, we introduce a theorem that establishes the conditions under which two families 
of scaling functions become biorthogonal. The subsequent theorem defines the projection operator associated with these scaling functions and proves its convergence properties, which form the foundation of the multiresolution structure.  
Before proceeding to the main results, we begin with the definition of biorthogonal linear canonical wavelets. 
\begin{defn}
Let $\psi, \widetilde{\psi} \in H^{\omega,A}_\mathcal{W}(\mathbb{R})$. The pair $(\psi, \widetilde{\psi})$ is called a set of biorthogonal linear canonical wavelets if the following conditions hold:

\begin{enumerate}
\item The collection 
$\{\psi_{j,k,A}(x) = 2^{j/2}\,\psi(2^{j}t - k)\,
e^{-\,i\frac{a}{2b}\!\left(t^{2} - \big(\tfrac{k}{2^{j}}\big)^{2}\right)},~j, k \in \mathbb{Z}\},$ forms a Riesz basis for $H^{\omega,A}_\mathcal{W}(\mathbb{R})$.
\item The collection $\{\widetilde{\psi}_{j,k,A}(x) = 2^{j/2}\,\widetilde{\psi}(2^{j}t - k)\,
e^{-\,i\frac{a}{2b}\!\left(t^{2} - \big(\tfrac{k}{2^{j}}\big)^{2}\right)},~j, k \in \mathbb{Z}\},$
also constitutes a Riesz basis of $H^{\omega,A}_\mathcal{W}(\mathbb{R})$.
\item The functions $\psi_{j,k,A}$ and $\widetilde{\psi}_{l,m,A}$ satisfy the \emph{biorthogonality property}:
\[
\langle \psi_{j,k,A}, \widetilde{\psi}_{l,m,A} \rangle_{\mathcal{W},A} =
\begin{cases} 
1, & \text{if } j = l \text{ and } k = m, \\ 
0, & \text{otherwise},
\end{cases}
\]
for all $j, k, l, m \in \mathbb{Z}$.
\end{enumerate}
\end{defn}

\begin{thm}
Consider $\phi, \widetilde{\phi} \in H_{\mathcal{W}}^{\omega, A}(\mathbb{R})$ and fix any $j \in \mathbb{Z}$. 
For each $k \in \mathbb{Z}$, construct the dilated, translated, and phase--modulated ultradistributions by
\begin{equation*}
\phi_{j,k,A}(t) = 2^{j/2}\,\phi(2^{j}t - k)\,
e^{-\,i\frac{a}{2b}\!\left(t^{2} - \big(\tfrac{k}{2^{j}}\big)^{2}\right)}, 
\qquad
\widetilde{\phi}_{j,k,A}(t) = 2^{j/2}\,\widetilde{\phi}(2^{j}t - k)\,
e^{-\,i\frac{a}{2b}\!\left(t^{2} - \big(\tfrac{k}{2^{j}}\big)^{2}\right)}.
\end{equation*}

Then, the two families $\{\phi_{j,k,A}\}_{k\in\mathbb{Z}}$ and 
$\{\widetilde{\phi}_{j,k,A}\}_{k\in\mathbb{Z}}$ form a pair of biorthogonal systems in 
$H_{\mathcal{W}}^{\omega, A}(\mathbb{R})$ if and only if the following relation,
\begin{equation}\label{eq4.1} 
\sum_{p=-\infty}^{\infty} 
\mathcal{W} \big(2^{j}(\mathsf{u} + 2\pi b p)\big)\,
L_{A}\!\left(e^{-\,i\frac{a}{2b}t^{2}}\phi\right)(\mathsf{u} + 2\pi b p)\,
\overline{L_{A}\!\left(e^{-\,i\frac{a}{2b}t^{2}}\widetilde{\phi}\right)(\mathsf{u} + 2\pi b p)}
\;=\;\frac{1}{2\pi b},
\end{equation}
is satisfied for almost every $\mathsf{u} \in \mathbb{R}$.
Furthermore, the following inequality also holds,
\begin{equation}
L_{A}\!\left(e^{-\,i\frac{a}{2b}t^{2}}\phi\right)(2^{-j}\mathsf{u})\,
\overline{L_{A}\!\left(e^{-\,i\frac{a}{2b}t^{2}}\widetilde{\phi}\right)(2^{-j}\mathsf{u})}
\;\leq\;\frac{(\mathcal{W}(\mathsf{u}))^{-1}}{2\pi b}.
\end{equation} 
\begin{proof} 
In view of the above definition, we begin by 
\begin{eqnarray*}
\langle \phi_{j,k,A}, \widetilde\phi_{j,m,A}\rangle_{\mathcal{W},A} &=& \int_{-\infty}^{\infty} \mathcal{W}(\mathsf{u}) \, L_A (\phi_{j,k,A})(\mathsf{u}) \overline{L_A (\widetilde\phi_{j,k,A})(\mathsf{u})} \, d\mathsf{u} \\
&=& \int_{-\infty}^{\infty} \mathcal{W}(2^j\mathsf{u}) e^{i \frac{a}{2b} (k^2 - m^2) - \frac{(k-m)}{b}\mathsf{u}}  L_A\left(e^{-i\frac{a}{2b}t^2}\phi\right)(\mathsf{u}) \\
&\times& \overline{L_A\left(e^{-i\frac{a}{2b}t^2} \widetilde \phi\right)(\mathsf{u})}  \, d\mathsf{u} \\ 
&=& \int_0^{2\pi b} e^{i \frac{a}{2b}  (k^2-m^2) - \frac{(k-m)}{b} \mathsf{u}} \sum_{p=-\infty}^{\infty} \mathcal{W}(2^j (\mathsf{u} + 2\pi bp)) \\ 
&\times&  L_A \left(e^{-i \frac{a}{2b} t^2} \phi\right) (\mathsf{u}+2\pi bp) \overline{L_A \left(e^{-i \frac{a}{2b} t^2} \widetilde\phi\right) (\mathsf{u}+2\pi bp)} \, d\mathsf{u},
\end{eqnarray*}
so, if we consider
\begin{equation*}
\sum_{p=-\infty}^{\infty} \mathcal{W}(2^j (\mathsf{u} + 2\pi bp)) L_A \left(e^{-i \frac{a}{2b} \mathsf{u}^2} \phi\right) (\mathsf{u}+2\pi bp) \overline{L_A \left(e^{-i \frac{a}{2b} \mathsf{u}^2} \widetilde\phi\right) (\mathsf{u}+2\pi bp)} = \frac{1}{2\pi b},
\end{equation*}
then,   
\begin{eqnarray*}
\left\langle \phi_{j,k,A}, \, \widetilde\phi_{j,m,A} \right\rangle = 
\begin{cases}
1, & \text{if } k = m \\
0, & \text{if } k \neq m.
\end{cases} 
\end{eqnarray*} 
Thus proof is complete.
\end{proof} 
\end{thm} 
\begin{prop}
 Let $\phi$ and $\widetilde{\phi}$ be elements of $H_\mathcal{W}^{\omega, A}(\mathbb{R})$.  
Assume that for every integer $ j$, the families $\{\phi_{j,k,A}\}$ and $\{\widetilde\phi_{j,k,A}\}$, $k\in \mathbb{Z}$ satisfy the pre-Riesz condition with bounds $\mathcal{B}$ and $\widetilde{\mathcal{B}}$, respectively, where the constants $\mathcal{B}, \widetilde{\mathcal{B}}$ do not depend on $j$. \\ Define the operator
\begin{equation*}
P_j : H_\mathcal{W}^{\omega, A}(\mathbb{R}) \to H_\mathcal{W}^{\omega, A}(\mathbb{R}), 
\qquad
P_j f = \sum_{k=-\infty}^{\infty} \langle f, \widetilde{\phi}_{j,k,A} \rangle_{\mathcal{W},A} \,\phi_{j,k,A},
\end{equation*} 

\begin{enumerate}
\item[(a)] 
Suppose that for almost every $\mathsf{u} \in \mathbb{R}$,
\begin{equation}
\lim_{j \to +\infty} 
\overline{\,L_A\!\big(e^{-i\frac{a}{2b}t^{2}} \widetilde{\phi}\big)(2^{-j}\mathsf{u})\,}\;
L_A\!\big(e^{-i\frac{a}{2b}t^{2}} \phi \big)(2^{-j}\mathsf{u}) 
= \frac{\big(\mathcal{W}(\mathsf{u})\big)^{-1}}{2\pi b}.
\end{equation}
Then, for every $f,g \in H_\mathcal{W}^{\omega, A}(\mathbb{R})$,
\begin{equation}
\lim_{j \to +\infty} \langle P_j f, g \rangle_{\mathcal{W},A} = \frac{1}{2\pi b}\langle f, g \rangle_{\mathcal{W},A}.
\end{equation}
\item[(b)]  
Assume there exist constants $B > 0$ and $\alpha > 0$ such that for all $j \leq 0$
\begin{equation}
\int_{-\infty}^{\infty} e^{\alpha \omega(\mathsf{u})} 
\bigl|L_A\!\big( e^{-i \tfrac{a}{2b} t^2} \widetilde{\phi} \big)(\mathsf{u})\bigr|^2 \, d\mathsf{u} 
\leq B.
\end{equation}
Then, for every $f \in H^{\omega,A}_\mathcal{W}(\mathbb{R})$,
\begin{equation}
\lim_{j \to -\infty} \|P_j f\|_{\mathcal{W},A} = 0.
\end{equation}
\end{enumerate}
\end{prop}

\begin{proof} To prove this, the strategy is to reduce the problem to the subspace $D_{\omega}^A(\mathbb{R})$, 
which is dense in $H_\mathcal{W}^{\omega,A}(\mathbb{R})$. 
Therefore, to prove part~(a), it is sufficient to establish the result 
for functions in $D_{\omega}^A(\mathbb{R})$.

For general functions $f, g \in H_\mathcal{W}^{\omega,A}(\mathbb{R})$, we approximate them by sequences 
$f_n, g_n \in D_{\omega}^A(\mathbb{R})$. 
Then,
\begin{eqnarray*}
 \langle P_j f, g \rangle_{\mathcal{W},A} - \langle f, g \rangle_{\mathcal{W},A} &=& \langle P_j f_n, g_n \rangle_{\mathcal{W},A} - \langle f_n, g_n \rangle_{\mathcal{W},A} + \big(\langle P_j f, g \rangle_{\mathcal{W},A}  \\
 &-& \langle P_j f_n, g_n \rangle_{\mathcal{W},A} \big) - \big( \langle f, g \rangle_{\mathcal{W},A} - \langle f_n, g_n \rangle_{\mathcal{W},A} \big)   
\end{eqnarray*}
\begin{eqnarray*} 
\text{and} \qquad \langle P_j f, g \rangle_{\mathcal{W},A} - \langle P_j f_n, g_n \rangle_{\mathcal{W},A} &=& \langle P_j f, g - g_n \rangle_{\mathcal{W},A} + \langle P_j (f - f_n), g_n \rangle_{\mathcal{W},A}, \\
\text{and}\qquad\langle f, g \rangle_{\mathcal{W},A} - \langle f_n, g_n \rangle_{\mathcal{W},A} &=& \langle f, g - g_n \rangle_{\mathcal{W},A} + \langle f - f_n, g_n \rangle_{\mathcal{W},A}.
\end{eqnarray*}

Consider $f, g \in D_{\omega}^A(\mathbb{R})$. Then, we have
\begin{equation}
\langle P_j f, g \rangle_{ \mathcal{W},A} = \sum_{k=-\infty}^{\infty} \langle f, \widetilde{\phi}_{jk} \rangle_{\mathcal{W},A} \langle \phi_{jk}, g \rangle_{\mathcal{W},A}.    
\end{equation}
So, we begin by computing 
\begin{eqnarray}
\langle f, \widetilde\phi_{j,k,A} \rangle_{\mathcal{W},A} &=& 2^{j/2} \int_{-\infty}^{\infty} \mathcal{W}(2^j\mathsf{u}) (L_Af)(2^j\mathsf{u})  e^{-i\frac{d}{2b}[(2^j\mathsf{u})^2-\mathsf{u}^2]-i\frac{a}{2b}\left(\frac{k}{2^j}\right)^2 + i\frac{k}{b}\mathsf{u}+i\frac{d}{2b}\mathsf{u}^2}  \notag \\ 
&\times& \overline{L_A(e^{-i\frac{a}{2b}t^2} \widetilde\phi)(\mathsf{u})} \,d\mathsf{u} \notag \\
 &=& 2^{j/2} \int_{0}^{2\pi b} e^{-i\frac{a}{2b}\left(\frac{k}{2^j}\right)^2+i\frac{k}{b}\mathsf{u}} \sum_{p=-\infty}^{\infty} \mathcal{W}(2^j(\mathsf{u}+2\pi bp)) (L_Af)(2^j(\mathsf{u}+2\pi bp)   \notag \\ 
 &\times& e^{-i\frac{d}{2b}[(2^{2j}-1)     (\mathsf{u}+2\pi bp)^2]} \overline{L_A(e^{-i\frac{a}{2b}t^2} \widetilde\phi)(\mathsf{u}+2\pi bp)} \,d\mathsf{u}. 
\end{eqnarray} 
And,  
\begin{eqnarray*}
\langle \phi_{j,k,A}, g\rangle_{ \mathcal{W},A} &=& 2^{j/2} \int_{0}^{2\pi b} e^{i\frac{a}{2b}\left(\frac{k}{2^j}\right)^2-i\frac{k}{b}\mathsf{u}} \sum_{p=-\infty}^{\infty} \mathcal{W}(2^j(\mathsf{u}+2\pi bp))\overline{(L_Ag)(2^j(\mathsf{u}+2\pi bp)}  \\ 
 &\times& e^{i\frac{d}{2b}[(2^{2j}-1)(\mathsf{u}+2\pi bp)^2]} L_A(e^{-i\frac{a}{2b}t^2}\phi)(\mathsf{u}+2\pi bp) \,d\mathsf{u}.
\end{eqnarray*}
Now, if we consider 
\begin{eqnarray*}
 \mu_k(\mathsf{u}) &=& e^{i\frac{a}{2b}(\frac{k}{2^j})^2-i\frac{k}{b}\mathsf{u}}, \\  
E_j(\mathsf{u}) &=& 2^{j/2} \sum_{p=-\infty}^{\infty} (L_Af)(2^j(\mathsf{u}+2\pi bp)  e^{-i\frac{d}{2b}[(2^{2j}-1)(\mathsf{u}+2\pi bp)^2]} \\
&\times& \overline{L_A(e^{-i\frac{a}{2b}t^2}\widetilde\phi)(\mathsf{u}+2\pi bp)} \,\mathcal{W}(2^j(\mathsf{u}+2\pi bp)), \\ 
\text{and}\qquad F_j(\mathsf{u}) &=& 2^{j/2} \sum_{p=-\infty}^{\infty} (L_Ag)(2^j(\mathsf{u}+2\pi bp)  e^{-i\frac{d}{2b}[(2^{2j}-1)(\mathsf{u}+2\pi bp)^2]} \\
&\times&\overline{L_A(e^{-i\frac{a}{2b}t^2}\phi)(\mathsf{u}+2\pi bp)} \mathcal{W}(2^j(\mathsf{u}+2\pi bp)), 
\end{eqnarray*}
then 
\begin{eqnarray*}
\langle P_j f, g \rangle_{ \mathcal{W},A} &=& \sum_{k=-\infty}^{\infty} \langle E_j, \mu_k \rangle_{L^2(\mathbb{T})} \langle \mu_k, F_j \rangle_{L^2(\mathbb{T})} \\
&=& \langle E_j, F_j \rangle_{L^2 (\mathbb{T})}.  
\end{eqnarray*} 
\begin{eqnarray*}
\text{Since,}~~\langle E_j, F_j \rangle_{L^2(\mathbb{T})} 
&=& 2^j \int_0^{2\pi b} \sum_{p=-\infty}^{\infty} \left[ 
(L_Af)\left(2^j(\mathsf{u} + 2\pi bp)\right) 
e^{-i\frac{d}{2b}\left[(2^{2j}-1)(\mathsf{u} + 2\pi bp)^2\right]} \right. \\
&\times& \overline{L_A\left(e^{-i\frac{a}{2b}t^2} \widetilde\phi(\mathsf{u} + 2\pi bp)\right)} 
\, \mathcal{W}(2^j(u+2\pi bp)) \\
&\times&  \sum_{k=-\infty}^\infty e^{i\frac{d}{2b} \left[(2^{2j}-1)(\mathsf{u} + 2\pi bk)^2\right]} 
L_A\left(e^{-i\frac{a}{2b}t^2} \phi\right)(\mathsf{u} + 2\pi bk) \\
&\times&  \left. \overline{(L_Ag) \left(2^j (\mathsf{u} + 2\pi bk)\right)}\, \mathcal{W}(2^j(u+2\pi bk)) \right] \, d\mathsf{u}.
\end{eqnarray*}
It follows that,
\begin{eqnarray*}
\langle P_j f, g \rangle_{ \mathcal{W},A} &=& \sum_{k=-\infty}^\infty \int_{-\infty}^{\infty} (L_Af)\left(\mathsf{u}\right) 
e^{-i\frac{d}{2b}(2^{2j}-1)\left[(2^{-j}\mathsf{u})^2-(2^{-j}\mathsf{u} + 2\pi bk)^2\right]}  \\
&\times& \overline{L_A\left(e^{-i\frac{a}{2b}t^2} \widetilde\phi)(2^{-j}\mathsf{u})\right)} L_A\left(e^{-i\frac{a}{2b}t^2} \phi\right)(2^{-j}\mathsf{u} + 2\pi bk)
\, \mathcal{W}(\mathsf{u})) \\
&\times& \overline{(L_Ag)(\mathsf{u}+2^j2\pi bk)} ~  \mathcal{W}(\mathsf{u}+2^j2\pi bk)   \, d\mathsf{u}.
\end{eqnarray*} 
Equivalently, it can be expressed as 
\begin{eqnarray*}
\langle P_j f, g \rangle_{ \mathcal{W},A} &=&  \int_{-\infty}^{\infty} (L_Af)\left(\mathsf{u}\right) \overline{L_A\left(e^{-i\frac{a}{2b}t^2} \widetilde\phi)(2^{-j}\mathsf{u})\right)} L_A\left(e^{-i\frac{a}{2b}t^2} \phi\right)(2^{-j}\mathsf{u})
\, \mathcal{W}(\mathsf{u}))  \\
&\times& \overline{(L_Ag) (\mathsf{u})} ~ \mathcal{W}(\mathsf{u}) \, d\mathsf{u} \\
&+& \sum_{k\neq 0,k=-\infty}^{\infty} \int_{-\infty}^{\infty} (L_Af)\left(\mathsf{u}\right) 
e^{-i\frac{d}{2b}(2^{2j}-1)\left[(2^{-j}\mathsf{u})^2-(2^{-j}\mathsf{u} + 2\pi bk)^2\right]} \\
&\times&  \overline{L_A\left(e^{-i\frac{a}{2b}t^2} \widetilde\phi)(2^{-j}\mathsf{u})\right)} L_A\left(e^{-i\frac{a}{2b}t^2} \phi\right)(2^{-j}\mathsf{u} + 2\pi bk)
\, \mathcal{W}(\mathsf{u})) \\
&\times& \overline{(L_Ag)(\mathsf{u} +2^j2\pi bk)}   \mathcal{W}(\mathsf{u}+2^j2\pi bk)   \, d\mathsf{u} \\[0.5em] 
&=& M_1 + M_2.
\end{eqnarray*}
From our assumption as $j \rightarrow \infty$, we conclude that
\begin{align*}
M_1 &= \int_{-\infty}^{\infty} (L_Af)\left(\mathsf{u}\right) \overline{L_A\left((e^{-i\frac{a}{2b}t^2} \widetilde\phi)(2^{-j}\mathsf{u})\right)} L_A\left(e^{-i\frac{a}{2b}t^2} \phi\right)(2^{-j}\mathsf{u})
\mathcal{W}(\mathsf{u}))\overline{(L_Ag)(\mathsf{u})}  \mathcal{W}(\mathsf{u})d\mathsf{u} \\ 
&= \frac{1}{2\pi b} \langle f, g \rangle_{ \mathcal{W},A} .
\end{align*}
Now we want to show that $M_2\rightarrow 0$, so let us denote  $S_j$ the absolute value of the sum over $k \neq 0$. We want to show that it converges to $0$ if $j \to +\infty$. Indeed, using \cite{Raj Kumar}, we get the following estimate: 
\begin{eqnarray*}
S_j = |M_2| &\leq& \sum_{k=-\infty}^\infty \int_{-\infty}^{\infty} | (L_Af)\left(\mathsf{u}\right)| |\overline{L_A\left(e^{-i\frac{a}{2b}t^2} \widetilde\phi)(2^{-j}\mathsf{u})\right)}| \mathcal{W}(\mathsf{u}+2^j2\pi bk)) \\ 
&\times& |L_A\left(e^{-i\frac{a}{2b}t^2} \phi\right)(2^{-j}\mathsf{u}+ 2\pi bk)| ~\overline{|(L_Ag)(\mathsf{u}+2^j 2\pi bk)|}\,\mathcal{W}(\mathsf{u})\, d\mathsf{u}\\  
&\leq& B\widetilde B \int_{-\infty}^{\infty} |(L_Af)(\mathsf{u})| (\mathcal{W}(\mathsf{u}))^{1/2} \sum_{k=-\infty}^\infty (\mathcal{W}(\mathsf{u}+2^j2\pi bk))^{1/2} \\
&\times& |(L_Ag)(\mathsf{u}+2^j2\pi bk)|\, d\mathsf{u} \\ 
&\leq& B\widetilde B \int_{-\infty}^{\infty} |(L_Af)(\mathsf{u})| (\mathcal{W}(\mathsf{u}))^{1/2} \left( \sum_{k=-\infty}^{\infty} \mathcal{W}(\mathsf{u}+2^j2\pi bk)^{1/2} \right)^{1/2}  \\
&\times& \bigg(\sum_{k=-\infty}^\infty (\mathcal{W}(\mathsf{u}+2^j2\pi bk))^{1/2} |(L_Ag)(\mathsf{u}+2^j2\pi bk)|^2 \bigg)^{1/2} \, d\mathsf{u} \\ 
&\leq& B\widetilde B \int_{-\infty}^{\infty} |(L_Af)(\mathsf{u})| (\mathcal{W}(\mathsf{u}))^{1/2} \left(\sum_{k=-\infty}^\infty \frac{1}{1+(\mathsf{u}+2^j2\pi bk)^2} \right)^{1/2} \\
&\times& \left( \sum_{k= -\infty}^{\infty} \mathcal{W}(\mathsf{u}+2^j2\pi bk)^{1/2} \right)^{1/2}  \, d\mathsf{u}\\ 
&\leq& 2^{-j} B\widetilde B \int_{-\infty}^{\infty} |(L_Af) (\mathsf{u})| (\mathcal{W}(\mathsf{u}))^{1/2} \left(\sum_{k=-\infty}^\infty \frac{1}{(2^{j}\mathsf{u}+2^j2\pi bk)^2}\right)^{1/2} \\
&\times&   \left( \sum_{k=-\infty}^{\infty} \mathcal{W}(\mathsf{u}+2^j2\pi bk)^{1/2} \right)^{1/2}\, d\mathsf{u} \rightarrow 0, ~~~\text{as} \quad j \rightarrow \infty. 
\end{eqnarray*}

\textbf{(b).}
 To prove the result, we aim to show that
$\lim_{j \to -\infty} \|P_j\|_{\mathcal{W}, A} = 0,$
that is, the sequence $\{\|P_j\|_{ \mathcal{W},A}\}$ is uniformly bounded. 
It is  sufficient to establish that $f \in D_{\omega}^A(\mathbb{R})$.
For each $j \in \mathbb{Z}$, we have
\begin{equation*}
\|P_j f\|_{\mathcal{W},A} = \sup_{\|g\| \leq 1} |\langle P_j f, g \rangle_{ \mathcal{W},A}| \leq B \left({\sum_{k=-\infty}^{\infty} |\langle f, \widetilde{\phi}_{jk} \rangle_{ \mathcal{W},A}|^2}\right)^{\frac{1}{2}}. 
\end{equation*}
By applying the right-hand side of the preceding inequality, we obtain, analogously to part (a),
\begin{eqnarray*}
 \|P_j f\|_{\mathcal{W},A}^2 &\leq& 2\pi b B^2 \sum_{k=-\infty}^\infty \int_{-\infty}^{\infty} |L_Af(\mathsf{u})| |L_A(e^{-i\frac{a}{2b}t^2} \widetilde\phi)(2^{-j}\mathsf{u})| \mathcal{W}(\mathsf{u}) \mathcal{W}(\mathsf{u}+2^j 2\pi bk)  \\
 &\times& |(L_Af)(\mathsf{u}+2^j2\pi bk)| |L_A(e^{-i\frac{a}{2b}t^2} \widetilde\phi)(2^{-j}\mathsf{u}+2\pi bk)|\, d\mathsf{u} \\
 &\leq& (2\pi b)^{1/2} B^2  \sum_{k=-\infty}^\infty \int_{-\infty}^{\infty} |L_Af(\mathsf{u})| |L_A(e^{-i\frac{a}{2b}t^2} \widetilde\phi)(2^{-j}\mathsf{u})| \mathcal{W}(\mathsf{u}) 
\end{eqnarray*}
 \begin{eqnarray*}  
 &\times& \mathcal{W}(\mathsf{u}+2^j 2\pi bk)^{1/2} |{(L_Af(\mathsf{u}+2^j2\pi bk)}|\,d\mathsf{u} \\
 &\leq& (2\pi b)^{1/2} B^2  \int_{-\infty}^{\infty} |L_Af(\mathsf{u})| |L_A(e^{-i\frac{a}{2b}t^2} \widetilde\phi)(2^{-j}\mathsf{u})| \mathcal{W}(\mathsf{u}) \\ 
 &\times& \bigg(\sum_{k=-\infty}^\infty \Big( \mathcal{W}(\mathsf{u}+2^j 2\pi bk)\Big)^{1/2} |{(L_Af)(\mathsf{u}+2^j2\pi bk)}|^2 \bigg)^{1/2}  \\ 
 &\times& \bigg( \sum_{k=-\infty}^{\infty} \Big(\mathcal{W}(\mathsf{u}+2^j 2\pi bk)\Big)^{1/2}\bigg)^{1/2} 
 \,d\mathsf{u} \\ 
 &\leq& (2\pi b)^{1/2} B^2  \int_{-\infty}^{\infty} |L_Af(\mathsf{u})| |L_A(e^{-i\frac{a}{2b}t^2} \widetilde\phi)(2^{-j}\mathsf{u})| \,\mathcal{W}(\mathsf{u}) \\ 
 &\times& \bigg(\sum_{k=-\infty}^\infty e^{-\rho' \mathcal{W}(\mathsf{u}+2^j2\pi bk)} \frac{1}{(1+(\mathsf{u}+2^j2\pi bk)^2} \bigg)^{1/2} \,d\mathsf{u} \\ 
 &\leq& (2\pi b)^{1/2} B^2 \int_{-\infty}^{\infty} \mathcal{W}(\mathsf{u}) |L_Af(\mathsf{u}) L_A(e^{-i\frac{a}{2b}t^2} \widetilde\phi)(2^{-j}\mathsf{u})|
  \\ 
  &\times& \bigg(\sum_{k=-\infty}^\infty \frac{1}{1+(\mathsf{u}+2^j2\pi bk)^2} \bigg)^{1/2} \,d\mathsf{u} \\ 
 &\leq& (2\pi b)^{1/2} B^2 \, 2^{-j/2} \int_{-\infty}^{\infty} \mathcal{W}(\mathsf{u}) |L_Af(\mathsf{u}) L_A(e^{-i\frac{a}{2b}t^2} \widetilde\phi)(2^{-j}\mathsf{u})| \,d\mathsf{u}. 
\end{eqnarray*}
For $(j\leq -1)$, by paper \cite{Raj Kumar}, it goes to zero as $j\rightarrow -\infty$.  
\end{proof}
It completes the proof of the theorem.

\section{Biorthogonal Linear Canonical Wavelets: Construction and Illustrative Example} 
In this section, we explain how biorthogonal linear canonical wavelets are constructed and describe their main properties.
The results obtained here form the basis for the discussion that follows. To improve  clarity of the theory, we include some examples that show how these ideas work in practice.  
Therefore, we begin by modifying the given norm to account for the fact that 
the dilation operator 
$(D_\alpha \phi)(x) = \alpha^{1/2}\phi(\alpha x)$
is not an isometry in the space $H_\mathcal{W}^{\omega,A}(\mathbb{R})$. 
Therefore, we modify the norm as follows 
\begin{equation}\label{updatednorm}
\| \phi \|_{\mathcal{W},A, \lambda} =  \left( \int_{-\infty}^{\infty} \left| \left(L_A \phi \right)(\mathsf{u}) \right|^2 \mathcal{W}( \lambda \mathsf{u}) \, d\mathsf{u} \right)^{1/2}, \lambda > 0. 
\end{equation}
Also inner product is defined as 
\begin{equation*}
  \langle f, g \rangle_{\mathcal{W},A,\lambda} = \int_{-\infty}^{\infty} (L_A f)(\mathsf{u}) \overline{(L_A g)(\mathsf{u})} \mathcal{W}(\lambda \mathsf{u}) \, d\mathsf{u}.
\end{equation*}
However, all results established in the previous section remain valid 
when the norm $\|\cdot\|_{\mathcal{W},\, A,\, \lambda}$ is used in place of $\|\cdot\|_{\mathcal{W}, \,A}$.

To construct biorthogonal linear canonical wavelets, we employ the method introduced  \cite{Walter}, later extended to Sobolev spaces in \cite{Bastin}, and further extend to generalized Sobolev space in \cite{Pandey} and provide explicit examples of such biorthogonal wavelets. So, We define $ V_j $ and $ \widetilde{V}_j $ as the closed linear spans of the sequences $ \{\phi_{j,k,A}\}_{k \in \mathbb{Z}} $ and $ \{\widetilde {\phi}_{j,k,A}\}_{k \in \mathbb{Z}} $, respectively. In the framework of wavelet theory, the collections $ \{V_j\}_{j \in \mathbb{Z}} $ and $ \{\widetilde{V}_j\}_{j \in \mathbb{Z}} $ form multiresolution analyses (MRAs) associated with the scaling functions $ \phi_{j,k,A} $ and $ \widetilde{\phi}_{j,k,A} $, respectively we see in \cite{Raj Kumar}. We assume that $ \{\phi_{0,k,A}\}_{k \in \mathbb{Z}} $ and $ \{\widetilde{\phi}_{0,k,A}\}_{k \in \mathbb{Z}} $ constitute Riesz bases for their respective closed linear spans $ V_0 $ and $ \widetilde{V}_0 $. In this framework,
the functions  $\phi$ and $\widetilde\phi \in H_\mathcal{W}^{\omega, A}(\mathbb{R})$ are biorthogonal if they satisfy 
\begin{equation}
\delta_{0,k} = \langle \phi_{0,0,A}(t), \widetilde\phi_{0, k,A}(t) \rangle_{\mathcal{W},\, A,\, \lambda}. 
\end{equation} 
According \eqref{eq4.1}, it is equivalent to 
\begin{equation}\label{eq5.2}
\sum_{k= -\infty}^{\infty} \mathcal{W}(\lambda (\mathsf{u} + 2\pi bk)) L_A \left(e^{-i \frac{a}{2b} t^2} \phi\right) (\mathsf{u}+2\pi bk) \overline{L_A \left(e^{-i \frac{a}{2b} t^2} \widetilde\phi\right) (\mathsf{u}+2\pi bk)} = \frac{1}{2\pi b}. 
\end{equation} 
We seek a solution for $\widetilde{\phi}_{0,0,A} \in V_0$, that is
\begin{equation}
\widetilde\phi_{0,0,A}(t) = \sum_{k=-\infty}^{\infty} \alpha_k \phi(t-k)e^{-i\frac{a}{2b}(t^2-k^2)},  \quad \quad \quad \text{where}~~ \alpha_k \in l^2(\mathbb{Z}). 
\end{equation} 
   
By applying the LCT, we obtain 
\begin{equation}
\big( L_A \big( e^{-i \frac{ a}{2b} t^2} \widetilde\phi \big)\big)( \mathsf{u} ) = \sum_{k=-\infty}^{\infty} \alpha_k \, e^{-i\frac{k}{b}\mathsf{u}+i \frac{a}{2b}k^2} \big( L_A \big( e^{-i \frac{ a}{2b} t^2} \phi \big)\big)( \mathsf{u} )
\end{equation} 
It can also be written as, 
\begin{equation}
\big( L_A \big( e^{-i \frac{ a}{2b} t^2} \widetilde\phi \big)\big)( \mathsf{u} ) = \mathcal{Z} (\mathsf{u}) \big( L_A \big( e^{-i \frac{ a}{2b} t^2} \phi \big)\big)( \mathsf{u} ), \label{eq5.5}
\end{equation} 
$\text{where}~~ \mathcal{Z}(\mathsf{u}) = \sum_{k=-\infty}^{\infty} \alpha_k \, e^{-i\frac{ k}{b}\mathsf{u}+i\frac{a}{2b}k^2}$. 
By substituting \eqref{eq5.5} into \eqref{eq5.2}, we get
\begin{equation*}
\sum_{k= -\infty} ^\infty \mathcal{W}(\lambda (\mathsf{u} + 2\pi bk)) L_A \left(e^{-i \frac{a}{2b} \mathsf{u}^2} \phi\right) (\mathsf{u}+2\pi bk) \overline{\mathcal{Z}(\mathsf{u}) \big( L_A \big( e^{-i \frac{ a}{2b} t^2} \phi \big)\big)(\mathsf{u}+2\pi bk}) = \frac{1}{2\pi b}.
\end{equation*} 
\begin{equation} \label{valueofa(u)}
\text{This implies,} \quad \overline{\mathcal{Z}(\mathsf{u})} = \frac{1}{2\pi b} \Bigg(\sum_{k= -\infty}^{\infty} \mathcal{W}(\lambda (\mathsf{u} + 2\pi bk)) \big|L_A \left(e^{-i \frac{a}{2b} \mathsf{u}^2} \phi\right) (\mathsf{u}+2\pi bk) \big|^2  \Bigg)^{-1}.
\end{equation}
We now present a example to illustrate and strengthen the preceding theory.
\begin{example}\label{ex:hat}
Consider the weight function $\mathcal{W}(\mathsf{u})=1+\mathsf{u}^{2}$, $\mathsf{u}\in\mathbb{R}$,
and the centred hat function
\begin{equation}\label{eq:hat}
\phi(t)=(1-|t|)_{+}=
\begin{cases}
1-|t|, & |t|< 1,\\
0, & |t|\ge 1.
\end{cases}
\end{equation}
\end{example}
Using \eqref{eqLCT}, the LCT of the  function is given by
\begin{align}
L_A\!\left(e^{-i\frac{a}{2b}t^{2}}\phi\right)(\mathsf{u})
&=\frac{1}{\sqrt{2\pi i b}}\,e^{i\frac{d}{2b}\mathsf{u}^{2}}
\int_{-1}^{1}(1-|t|)\,e^{-i\frac{\mathsf{u}}{b}t}\,dt \nonumber\\
&=\frac{1}{\sqrt{2\pi i b}}\,e^{i\frac{d}{2b}\mathsf{u}^{2}}
\left(\frac{\sin\left(\frac{\mathsf{u}}{2b}\right)}{\frac{\mathsf{u}}{2b}}\right)^{2}.
\label{eq:LCT_hat}
\end{align}
Consequently,
\begin{equation}\label{eq:LCT_hat_mod}
\left|L_A\!\left(e^{-i\frac{a}{2b}t^{2}}\phi\right)(\mathsf{u})\right|^{2}
=\frac{1}{2\pi b}\left(\frac{\sin\left(\frac{\mathsf{u}}{2b}\right)}{\frac{\mathsf{u}}{2b}}\right)^{4}.
\end{equation}
For the scaled weight, we have
\begin{equation}\label{eq:weight_scaled}
\mathcal{W}(\lambda u)
=1+\lambda^{2}\mathsf{u}^{2}
=1+4\lambda^{2}b^{2}\left(\frac{\mathsf{u}}{2b}\right)^{2}.
\end{equation}
Since $\sin^{4}\!\left(\frac{\mathsf{u}+2\pi bk}{2b}\right)=\sin^{4}\!\left(\frac{\mathsf{u}}{2b}\right)$
for all $k\in\mathbb{Z}$, it follows from \eqref{eq:LCT_hat_mod} and \eqref{eq:weight_scaled} that we obtain
\begin{align}
&\sum_{k=-\infty}^{\infty}
\mathcal{W}\big(\lambda(\mathsf{u}+2\pi b k)\big)
\left|L_A\!\left(e^{-i\frac{a}{2b}t^{2}}\phi\right)(\mathsf{u}+2\pi b k)\right|^{2}
\nonumber\\
&=\frac{1}{2\pi b}\sum_{k=-\infty}^{\infty}
\left[1+4\lambda^{2}b^{2}
\left(\frac{\mathsf{u}+2\pi b k}{2b}\right)^{2}\right]
\frac{\sin^{4}\!\left(\frac{\mathsf{u}}{2b}\right)}
{\left(\frac{\mathsf{u}+2\pi b k}{2b}\right)^{4}}
\nonumber\\
&=\frac{1}{2\pi b}\sum_{k=-\infty}^{\infty}
\left(\frac{\sin\!\left(\frac{\mathsf{u}}{2b}\right)}
{\frac{\mathsf{u}+2\pi b k}{2b}}\right)^{4}
+\frac{4\lambda^{2}b^{2}}{2\pi b}\sum_{k=-\infty}^{\infty}
\frac{\sin^{4}\!\left(\frac{\mathsf{u}}{2b}\right)}
{\left(\frac{\mathsf{u}+2\pi b k}{2b}\right)^{2}}.
\label{eq:split_sum}
\end{align}

We use the two classical sinc identities
(see \cite[Ch.~7]{signal})
\begin{align}
\sum_{k=-\infty}^{\infty}
\left(\frac{\sin\!\left(\frac{\mathsf{u}}{2b}\right)}
{\frac{\mathsf{u}+2\pi b k}{2b}}\right)^{4}
&=\frac{2+\cos\!\left(\frac{\mathsf{u}}{b}\right)}{3},
\label{eq:sinc4_id}\\[4pt]
\text{and}\qquad\sum_{k=-\infty}^{\infty}
\left(\frac{\sin\!\left(\frac{\mathsf{u}}{2b}\right)}
{\frac{\mathsf{u}+2\pi b k}{2b}}\right)^{2}
&=1.
\label{eq:sinc2_id}
\end{align}
Then \eqref{eq:split_sum} becomes
\begin{align}
&\frac{1}{2\pi b}\left[
\frac{2+\cos\!\left(\frac{\mathsf{u}}{b}\right)}{3}
+4\lambda^{2}b^{2}\frac{1-\cos\!\left(\frac{\mathsf{u}}{b}\right)}{2}
\right]
\nonumber\\
&={\frac{1}{6\pi b}}
\left[2+\cos\!\left(\frac{\mathsf{u}}{b}\right)
+6\lambda^{2}b^{2}-6\lambda^{2}b^{2}\cos\!\left(\frac{\mathsf{u}}{b}\right)\right]
\nonumber\\
&={\frac{1}{6\pi b}}\left[
\big(2+6\lambda^{2}b^{2}\big)
-\big(6\lambda^{2}b^{2}-1\big)\cos\!\left(\frac{\mathsf{u}}{b}\right)
\right]
\nonumber\\
&=\frac{1}{6\pi b}
\Big[\mathcal{A}-\mathcal{B}\cos\!\left(\frac{\mathsf{u}}{b}\right)\Big],
\label{eqmain}
\end{align}
where
\begin{equation}\label{eq:AB}
\mathcal{A}=2+6\lambda^{2}b^{2},
\qquad
\mathcal{B}=6\lambda^{2}b^{2}-1.
\end{equation}
Substituting \eqref{eqmain} into \eqref{valueofa(u)}, we obtain
\begin{equation}\label{eq:Z_hat}
\overline{\mathcal{Z}(\mathsf{u})}=\mathcal{Z}(\mathsf{u})
=\frac{3}{\mathcal{A}-\mathcal{B}\cos\left(\frac{\mathsf{u}}{b}\right)}.
\end{equation} 
Moreover, from \eqref{eq5.5}, it follows that
\begin{equation}\label{eq:dual_LCT}
L_A\!\left(e^{-i\frac{a}{2b}t^{2}}\widetilde{\phi}\right)(\mathsf{u})
=\frac{1}{\sqrt{2\pi i b}}\,e^{i\frac{d}{2b}\mathsf{u}^{2}}\,
\frac{3}{\mathcal{A}-\mathcal{B}\cos\left(\frac{\mathsf{u}}{b}\right)}
\left(\frac{\sin\left(\frac{\mathsf{u}}{2b}\right)}{\frac{\mathsf{u}}{2b}}\right)^{2}.
\end{equation}
By applying the inverse LCT to \eqref{eq:dual_LCT}, we obtain the corresponding dual
scaling function
\begin{equation*}
\widetilde{\phi}(t)=\frac{3}{2\pi b}
\int_{-\infty}^{\infty}
\frac{e^{i\frac{t\mathsf{u}}{b}}}{\mathcal{A}-\mathcal{B}\cos\left(\frac{\mathsf{u}}{b}\right)}
\left(\frac{\sin\left(\frac{\mathsf{u}}{2b}\right)}{\frac{\mathsf{u}}{2b}}\right)^{2}d\mathsf{u}.    
\end{equation*}
By using the Fourier series expansion of
$\left(\mathcal{A}-\mathcal{B}\cos\left(\frac{\mathsf{u}}{b}\right)\right)^{-1}$, whose coefficients
are obtained from \cite[formula 3.613(1)]{gradshteyn}, we get
\begin{equation*}
\widetilde{\phi}(t)=\frac{3}{\sqrt{\mathcal{A}^{2}-\mathcal{B}^{2}}}
\sum_{k=-\infty}^{\infty}
\left(\frac{\mathcal{B}}{\mathcal{A}+\sqrt{\mathcal{A}^{2}-\mathcal{B}^{2}}}\right)^{|k|}
\big(1-|t-k|\big)_{+}. 
\end{equation*}
\section{Linear canonical Wavelet as a frame}
For this section we follow the approach given in \cite{discretelcwt,Bastin, Biorthogonal}. 
Since $\{\phi_{j,k,A}\}_{k\in\mathbb{Z}}$ and $\{\widetilde{\phi}_{j,k,A}\}_{k\in\mathbb{Z}}$ form a orthonormal bases of the  spaces $V_j$ and $\widetilde{V}_j$, respectively, so if $\phi \in V_0 \subset V_1 $, then
\begin{eqnarray}
 \phi_{0,0,A}(t) &=& \sum_{k= -\infty}^{\infty} h_k \phi_{1,k,A}(t)    \\ 
 \widetilde{\phi}_{0,0,A}(t) &=& \sum_{k= -\infty}^{\infty} \widetilde{h}_k \widetilde{\phi}_{1,k,A}(t), 
\end{eqnarray}
where $h_k, \widetilde{h_k} \in l^2(\mathbb{Z})$.  \\ 
Applying the LCT to both sides of $\phi_{0,0,A}$, we obtain 
\begin{eqnarray*}
 L_A \big( e^{-i \frac{ a}{2b} t^2} \phi \big)( \mathsf{u} ) &=& \sqrt{2} \sum_{k=-\infty}^{\infty}  h_k \, L_A \big( \phi(2t-k) e^{-i \frac{ a}{2b} (t^2-(\frac{k}{2})^2)}  \big)( \mathsf{u} )   \\ 
 &=& \frac{1}{\sqrt{2}} \sum_{k=-\infty}^{\infty} h_k \, e^{-i \frac{  \mathsf{u}}{2b} k +i \frac{a}{2b}k^2+ i \frac{d}{2b}(\frac{3}{4}u^2)} \, L_A \big( e^{-i \frac{a}{2b}t^2}  \phi \big) \Big( \frac{\mathsf{u}}{2} \Big). 
\end{eqnarray*}
Therefore, we may write
\begin{eqnarray} \label{Aeq6.3}
 L_A \big( e^{-i \frac{ a}{2b} t^2} \phi \big)( \mathsf{u} ) = e^{i \frac{d}{2b}(\frac{3}{4} u^2)} H_{A, 0}\Big( \frac{\mathsf{u}}{2}\Big)  L_A \big( e^{-i \frac{ a}{2b} t^2} \phi) \Big(\frac{\mathsf{u}}{2}\Big) 
\end{eqnarray}
where, 
\begin{equation}
H_{A, 0}\big( \mathsf{u}\big) = \frac{1}{\sqrt{2}} \,  \sum_{k= -\infty} ^\infty h_k e^{-i \frac{k}{b}\mathsf{u} +i \frac{a}{8b}k^2},   
\end{equation}
which is $2\pi b$-periodic. \\
Similarly, we obtain the corresponding result for $\widetilde{\phi}_{0,0,A}$ 
\begin{eqnarray} \label{Aeq6.5}
 L_A \big( e^{-i \frac{ a}{2b} t^2} \widetilde\phi \big)( \mathsf{u} ) = e^{i \frac{d}{2b}(\frac{3}{4} u^2)}\widetilde H_{A, 0}\Big( \frac{\mathsf{u}}{2}\Big)  L_A \big( e^{-i \frac{ a}{2b} t^2} \widetilde\phi) \Big(\frac{\mathsf{u}}{2}\Big) 
\end{eqnarray}
where, 
\begin{equation}
 \widetilde H_{A, 0}\big( \mathsf{u}\big) = \frac{1}{\sqrt{2}} \, \sum_{k= -\infty} ^\infty \widetilde h_k \, e^{-i \frac{k}{b}\mathsf{u} +i \frac{a}{8b}k^2}.   
\end{equation}
Which is also a $2\pi b$-periodic function. \\ 
By the biorthogonality of $\{\phi_{j,k,A}\}_{k\in\mathbb{Z}}$ and 
$\{\widetilde{\phi}_{j,k}\}_{k\in\mathbb{Z}}$ from Theorem 4.1, they satisfy  
\begin{equation}\label{Aeq6}
\sum_{k= -\infty} ^\infty \mathcal{W}(2^j (\mathsf{u} + 2\pi bk)) L_A \left(e^{-i \frac{a}{2b} t^2} \phi\right) (\mathsf{u}+2\pi bk) \overline{\big( L_A \big( e^{-i \frac{ a}{2b} t^2} \widetilde\phi \big)\big)(\mathsf{u})} = \frac{1}{2\pi b}.
\end{equation} 
Substitute \eqref{Aeq6.3} and \eqref{Aeq6.5} in \eqref{Aeq6}, we get 
\begin{eqnarray}
&&\sum_{k=-\infty}^{\infty} \mathcal{W}(2^j (\mathsf{u} + 2\pi bk)) \, H_{A, 0} \Big( \frac{u+2\pi bk}{2}\Big)  L_A \left(e^{-i \frac{a}{2b} \mathsf{u}^2} \phi\right)\Big( \frac{u+2\pi bk}{2}\Big) \notag \\ 
&\times& \overline{\widetilde H_{A, 0} \Big( \frac{u+2\pi bk}{2}\Big)}\, \overline{L_A \left(e^{-i \frac{a}{2b} \mathsf{u}^2} \widetilde\phi\right)\Big( \frac{u+2\pi bk}{2}\Big)} = \frac{1}{2 \pi b}.
\end{eqnarray}
Decomposing the sum into its even and odd parts and using the $2\pi b$-periodicity and also this is true for any $u$ so replacing $u$ by $2u$, we obtain
\begin{eqnarray}
 H_{A, 0}\big( {\mathsf{u}}\big) \widetilde H_{A, 0}\big( {\mathsf{u}}\big) + H_{A, 0}\big( {\mathsf{u}}+\pi b\big) \, \widetilde H_{A, 0}\big( {\mathsf{u}}+\pi b\big)    = 1.
\end{eqnarray} 
Further, we consider there exist a $C > 0$ such that
\begin{equation}
 \sup_{\mathsf{u} \in \mathbb{R}} 
\left| H_{A,0}(\mathsf{u}) \right| \le C , \qquad 
\sup_{\mathsf{u} \in \mathbb{R}} 
\left| \widetilde{H}_{A,0}(\mathsf{u}) \right| \le C ,
\end{equation}
and
\begin{equation}\label{Bound}
\left|
\begin{array}{c}
{L_A(e^{-i\frac{a}{2b}t^2}\phi})(\mathsf{u}) \\[3pt]
{{L_A(e^{-i\frac{a}{2b}t^2}\widetilde{\phi}}})(\mathsf{u})
\end{array}
\right|
\le 
\frac{\mathcal{A}}
{(\mathcal{W}(2^j\mathsf{u}))^{1/2} (1 + |\mathsf{u}|)
^{\frac{1}{2} + \epsilon}}
\end{equation} 
for some $\varepsilon, \mathcal{A} > 0$.

Similarly, we consider $\psi_{j,k,A}$ and $\widetilde\psi_{j,k,A}$ is the element of $W_j$ and $\widetilde{W_j}$, where $W_j$ and $\widetilde{W_j}$ are the orthogonal complements of $V_j$ and $\widetilde{V_j}$ in $V_{j+1}$ and $\widetilde{V}_{j+1}$ respectively. Here 
\begin{eqnarray*}
 \psi_{j,k,A} (t) &=& 2^{j/2} \psi(2^j t-k) e^{-i\frac{a}{2b}\big(t^2-\big(\frac{k}{2^j}\big)^2\big)}  \\
 \widetilde{\psi}_{j,k,A} (t) &=& 2^{j/2} \widetilde\psi(2^j t-k) e^{-i\frac{a}{2b}\big(t^2-\big(\frac{k}{2^j}\big)^2\big)}
\end{eqnarray*}
    
Following the technique of  \cite[p.~416]{Deb}, we construct 
\begin{eqnarray}
L_A(e^{-i\frac{a}{2b}t^2}\psi)(2\mathsf{u})
&=&  e^{-i\mathsf{u}/b} e^{i\frac{d}{2b}(\frac{3}{8}\mathsf{u}^2)} \overline{H}_{A, 0}(\mathsf{u} + \pi b) L_A(e^{-i\frac{a}{2b}t^2}{\phi})(\mathsf{u}), \\ 
L_A(e^{-i\frac{a}{2b}t^2}\widetilde{\psi})(2\mathsf{u})
&=& e^{-i\mathsf{u}/b} e^{i\frac{d}{2b}(\frac{3}{8}\mathsf{u}^2)} \overline{\widetilde{H}} _{A, 0}(\mathsf{u} + \pi b) L_A(e^{-i\frac{a}{2b}t^2}\widetilde{\phi})(\mathsf{u}).
\end{eqnarray}
Now we go for main Result:
\begin{lem}\label{Lemma6.1} 
For every integer $j$, each of the family 
$\phi_{j,k,A}$, $\widetilde{\phi}_{j,k,A}$, 
$\psi_{j,k,A}$  and  $\widetilde{\psi}_{j,k,A}$, fulfil the pre-Riesz condition, where $k \in \mathbb{Z}$.
\begin{proof}
As the definitions of the various families indicate, it is sufficient to analyze only one of them. Therefore, we focus on the family $\{\phi_{j,k,A}\}_{k \in \mathbb{Z}}$ and using \eqref{Bound}. For any finite collection of complex numbers $\{\alpha_k\}$, we obtain 
\begin{eqnarray*}
\left\|
\sum_{k=-\infty}^\infty\alpha_k \phi_{j,k,A}
\right\|_{\mathcal{W}, A}^2
&=& \int_{-\infty}^{\infty}  
\mathcal{W}(\mathsf{u})  \left|\sum_{k=-\infty}^\infty\alpha_k L_A(\phi_{j,k,A})(\mathsf{u}) \right|^2 \,d\mathsf{u} \\ 
&=& \int_{-\infty}^{\infty} \mathcal{W}(2^j\mathsf{u})\left|\sum_{k=-\infty}^\infty \alpha_ke^{i\frac{a}{2b}(\frac{k}{2^j})^2-i\frac{k}{b}\mathsf{u}}\right|^2 \left|L_A(e^{-i\frac{a}{2b}t^2}\phi)(\mathsf{u})\right|^2\,d\mathsf{u} \\ 
&\leq& \int_{-\infty}^{\infty} \mathcal{W}(2^j\mathsf{u})\left|\sum_{k=-\infty}^\infty \alpha_ke^{i\frac{a}{2b}(\frac{k}{2^j})^2-i\frac{k}{b}\mathsf{u}}\right|^2 \frac{A^2}{\mathcal{W}(2^j\mathsf{u})(1+|\mathsf{u}|)^{1+2\mathsf{\epsilon}}} \,d\mathsf{u} \\
&\leq&   \int_{0}^{2\pi b} \sum_{k=-\infty}^\infty \left| \alpha_k \right|^2 \sum_{p=-\infty}^{\infty} \frac{\mathcal{A}^2}{(1+|u+2\pi bp|)^{1+2\epsilon}} \\ 
&\leq& 2\pi b \,\mathcal{C} \sum_{k=-\infty}^{\infty}|\alpha_k|^2, 
\end{eqnarray*} 
where $\mathcal{C} >0$.
\end{proof}
\end{lem}
For each integer $j$, we introduce the linear and continuous mappings  
\[
P_j : H_\mathcal{W}^{\omega, A}(\mathbb{R}) \rightarrow H_\mathcal{W}^{\omega, A}(\mathbb{R}), \qquad 
P_j f = \sum_{k=-\infty}^{\infty} \langle f , \widetilde{\phi}_{j,k} \rangle\, \phi_{j,k,A},
\]
and  
\[
Q_j : H_\mathcal{W}^{\omega, A}(\mathbb{R}) \rightarrow H_\mathcal{W}^{\omega, A}(\mathbb{R}), \qquad
Q_j f = \sum_{k=-\infty}^{\infty} \langle f , \widetilde{\psi}_{j,k} \rangle\, \psi_{j,k,A}.
\]

Similarly, we can define $\widetilde{P}_j$ and $\widetilde{Q}_j$.
\\ \\

\begin{thm}
Consider  there exists a constant $B > 0$ such that 
\begin{equation*}
 \sup_{\mathsf{u} \in \mathbb{R}} \bigl| H_{A,0}(\mathsf{u} + \pi b) \bigr| \le B |\mathsf{u}|,
\qquad
\sup_{\mathsf{u} \in \mathbb{R}} \bigl| \widetilde{H}_{A,0}(\mathsf{u} + \pi b) \bigr| \le B |\mathsf{u}|.   
\end{equation*}
Under this assumption, there exist positive constants $R_1$ and $R_2$, such that 
\begin{equation*}
R_1 \|f\|_{\mathcal{W}, A}^{2}
\;\le\;
\sum_{j=-\infty}^{\infty} \sum_{k=-\infty}^\infty
\left| \langle \psi_{j,k,A}, f \rangle \right|^{2}
\;\le\;
R_2 \|f\|_{\mathcal{W}, A}^{2},
\end{equation*} 
for all $f \in H_\mathcal{W}^{\omega,A}(\mathbb{R})$.
An analogous result holds for the functions $\widetilde{\psi}_{j,k,A}$. 
That means, the collections $\{\psi_{j,k,A}\}_{j,k \in \mathbb{Z}}$ and 
$\{\widetilde{\psi}_{j,k,A}\}_{j,k \in \mathbb{Z}}$ each form a frame for 
$H_\mathcal{W}^{\omega,A}(\mathbb{R})$. 
\begin{proof}
Let $f \in H_{\mathcal{W}}^{\omega, A}(\mathbb{R})$. Then 
\begin{eqnarray*}
Q_j(f) &=& P_{j+1} (f) - P_j (f) \\ 
\text{Hence} \quad \sum_{j=-J}^{J} Q_j(f) &=& \sum_{j=-J}^{J} \Big(P_{j+1} (f) - P_j (f) \Big).
\end{eqnarray*}
Since, 
\begin{equation*}
 \lim_{j\rightarrow \infty} P_j(f) = f \qquad\text{and}  \qquad \lim_{j\rightarrow -\infty} P_j(f) = 0
\end{equation*}
then 
\begin{equation}
f = \lim_{j\rightarrow +\infty} \sum_{j=-J}^{J}   \sum_{k=-\infty}^{\infty} \langle f , \widetilde{\psi}_{j,k,A} \rangle\, \psi_{j,k,A}.
\end{equation} 
For $f\in H_{\mathcal{W}}^{\omega,A}(\mathbb{R})$
, we want to show that there exist $R_1$ such that 
\begin{equation*}
R_1 \|f\|_{\mathcal{W}, A}^{2} \leq \sum_{j=-\infty}^{\infty} \sum_{k=-\infty}^\infty
\left| \langle \psi_{j,k,A}, f \rangle \right|^{2}.
\end{equation*}
Then by using the preceding arguments \eqref{normP}, we get 
\begin{eqnarray*}
\|f\|_{\mathcal{W}, A} &=& \sup_{\|g\| \le 1}
\left| \left\langle \sum_{j=-\infty}^{\infty} \sum_{k=-\infty}^\infty 
\langle f, \widetilde{\psi}_{j,k,A} \rangle_{\mathcal{W}, A}  \psi_{j,k,A}, g \right\rangle_{\mathcal{W}, A} \right| \\ 
&\leq& \sqrt{C_1} \left( \sum_{j=-\infty}^{\infty} \sum_{k=-\infty}^\infty 
\left|\langle f, \widetilde{\psi}_{j,k} \rangle_{\mathcal{W}, A} \right|^2 \right)^{1/2} \\
\text{So}, \qquad R_1 \|f\|_{\mathcal{W}, A}^2&\leq& \sum_{j=-\infty}^{\infty} \sum_{k=-\infty}^\infty 
\left|\langle f, \widetilde{\psi}_{j,k} \rangle_{\mathcal{W}, A} \right|^2 
\end{eqnarray*} 
and also similarly for $\widetilde{\psi}$.
Hence now we show the existence of $R_2 > 0$ such that 
\begin{equation*}
\sum_{j=-\infty}^{\infty} \sum_{k=-\infty}^\infty 
|\langle f, \psi_{j,k,A} \rangle_{\mathcal{W}, A}|^2 \leq R_2 \|f\|_{\mathcal{W}, A}^2 
\quad \text{and} \quad 
\sum_{j=-\infty}^{\infty} \sum_{k=-\infty}^\infty 
|\langle f, \widetilde{\psi}_{j,k} \rangle_{\mathcal{W}, A}|^2 \leq R_2 \|f\|_{\mathcal{W}, A}^2.
\end{equation*}
Since $\psi_{j,k,A}$ is satisfy pre-Riesz condition so $\sum_{k=-\infty}^\infty |\langle f, \psi_{j,k,A} \rangle_{\mathcal{W}, A}|^2$ converges by Lemma \ref{Lemma6.1} and from \cite[p.~8]{Raj Kumar}. Moreover, for all $\delta \in ]0,1[$ such that $(1 - \delta)(1 + 2\varepsilon) > 1$ and 
$\forall j \in \mathbb{Z}$, we have 
\begin{eqnarray*}
\sum_{k=-\infty}^\infty |\langle f, \psi_{j,k,A} \rangle_{\mathcal{W}, A}|^2 
&=& 2^{-j} \sum_{k=-\infty}^\infty
\left|\int_{-\infty}^{\infty} \mathcal{W}(\mathsf{u}) L_A(f)(\mathsf{u}) e^{-i\frac{d}{2b}\mathsf{u}^2-i\frac{a}{2b}(\frac{k}{2^j})^2+i\frac{k}{b}2^{-j}\mathsf{u}}\right. \\
&\times&  \left. e^{i\frac{d}{2b}(2^{-j}\mathsf{u})^2}\overline{L_A\left(e^{-i\frac{a}{2b}t^2} {\psi}\right)(2^{-j}\mathsf{u})}\,d\mathsf{u} \right|^2  \\ 
&=& 2\pi b \int_0^{2^{j}2\pi b} \left|\sum_{p=\infty}^{-\infty} \mathcal{W}(\mathsf{u}+2^j2\pi bp) (L_Af)(\mathsf{u}+2^j 2\pi bp)  \right. \\ 
&\times& \left. \overline{L_A\left( e^{-i\frac{a}{2b}t^2} {\psi}\right)(2^{-j}\mathsf{u}+2\pi bp)} e^{-i\frac{d}{2b}(\mathsf{u}+2^{j+1}\pi bp)^2-i\frac{a}{2b}\left(\frac{k}{2^j}\right)^2} \right. \\ 
&\times& \left. e^{i\frac{k}{b}(2^{-j}\mathsf{u}+2\pi bp)}\right|^2 \\
&\leq& 2\pi b \int_0^{2^{j}2\pi b} \left(\sum_{p=-\infty}^{\infty} \left(\mathcal{W}(\mathsf{u}+2^j2\pi bp)\right)^{(1+\delta)}  \right. \\
&\times& \left|(L_Af)(\mathsf{u}+2^j 2\pi bp)\right|^2 \left. \left|L_A\left(e^{-i\frac{a}{2b}t^2} {\psi}\right)(2^{-j}\mathsf{u}+2\pi bp)\right| ^{2\delta}\right)  \\
&\times& \left( \sum_{l=-\infty}^{\infty} \left(\mathcal{W}(\mathsf{u}+2^j2\pi bl)\right)^{(1-\delta)} \right.\\
&\times& \left. \left|L_A\left(e^{-i\frac{a}{2b}t^2} {\psi}\right)(2^{-j}\mathsf{u}+2\pi bl)\right|^{2(1-\delta)} \right)\, d\mathsf{u} \\  
&\leq& 2\pi b \int_{-\infty}^{\infty} \left( \left(\mathcal{W}(\mathsf{u})\right) ^{(1+\delta)} \left|(L_Af)(\mathsf{u})\right|^2  \right. \\
&\times& \left. \left|L_A\left(e^{-i\frac{a}{2b}t^2} {\psi}\right)(2^{j}\mathsf{u}) \right|^{2\delta} \right) \\
&\times& \left( \sum_{l=-\infty}^{\infty} \left(\mathcal{W}(\mathsf{u}+2^j2\pi bl)\right)^{(1-\delta)} \right. \\
&\times& \left. \left|L_A\left(e^{-i\frac{a}{2b}t^2} {\psi}\right)(2^{-j}\mathsf{u}+2\pi bl)\right|^{2(1-\delta)}\right)\, d\mathsf{u}.
\end{eqnarray*} 
Now we operate summation for $j$ 
\begin{eqnarray*}
\sum_{j=-\infty}^{\infty}\sum_{k=-\infty}^\infty |\langle f, \psi_{j,k,A} \rangle_{\mathcal{W}, A}|^2&\leq& 2\pi b \, \mathcal{R} \int_{-\infty}^{\infty} (\mathcal{W}(\mathsf{u}))^{1+\delta} |L_Af(\mathsf{u})|^2 \\
&\times& \sum_{j=-\infty}^{\infty} |L_A(e^{-i\frac{a}{2b}t^2}\psi)(2^{-j}\mathsf{u})|^{2\delta} \, d\mathsf{u}
\end{eqnarray*}
\begin{eqnarray*} 
&\leq& 2\pi b \, \mathcal{R}~ \|f\|^2  \\ 
&\times& \left( \sup_{{1\leq \mathsf{u} \leq2}}  \sum_{j=-\infty}^{\infty} \left( \mathcal{W}(\mathsf{u})^{\delta} \left|L_A(e^{-i\frac{a}{2b}t^2}\psi)(2^{-j}\mathsf{u})\right|^{2\delta} \right)\,d\mathsf{u} \right) \\ 
&\leq& R_2~ \|f\|_{\mathcal{W}, A}^2.
\end{eqnarray*} 
This completes the proof of theorem.
\end{proof}
\end{thm}

\section{Potential Applications}
In this section, we discuss several potential applications of the proposed LCWT in generalized Sobolev-type spaces, including signal representation in Sobolev spaces, phase-space analysis, and denoising and feature extraction.

\subsection{Signal Representation and Reconstruction Using Biorthogonal LCW in Generalized Sobolev Spaces}
The proposed LCWT provides a structured framework for representing signals in generalized Sobolev spaces, where both functions and their weak derivatives are incorporated through suitable norms \cite{Adams}. The biorthogonal wavelet system generates dual frames that ensure stability, boundedness, and perfect reconstruction of signals in these spaces \cite{10lectures, Biorthogonal,Han}. Furthermore, the additional degrees of freedom introduced by the linear canonical transform enable adaptive time--frequency localization, making the representation suitable for signals with varying smoothness and local regularity. This framework also supports norm equivalence and convergence results in Sobolev-type settings.

\subsection{Phase-Space Analysis in Optical Signal Processing via Biorthogonal Linear Canonical Wavelet Transform}
The proposed transform inherits key structural properties of the linear canonical transform, which generalizes the Fourier and fractional Fourier transforms \cite{LCT,Almeida}. This enables a natural formulation of signals in phase-space domains, where both spatial and frequency characteristics can be analyzed simultaneously. In generalized Sobolev spaces, the distribution of energy and regularity of signals can be characterized using weighted norms associated with LCWT coefficients. The combined action of dilation, modulation, and canonical parameters provides enhanced localization, making the transform particularly suitable for analyzing chirp-like signals, wave propagation, and optical systems.

\subsection{LCWT-Based Denoising and Feature Extraction of Nonstationary Signals}
The incorporation of Sobolev-type norms allows the proposed LCWT to effectively control noise while preserving essential structural features of signals. In such spaces, smoothness constraints are naturally expressed via derivative-based norms, which are fundamental in regularization theory \cite{Evans}. The multiresolution decomposition of LCWT separates signal components across different scales, and the decay behavior of wavelet coefficients in Sobolev spaces ensures that noise contributions can be attenuated through thresholding techniques \cite{signal,UVWavelet}. Consequently, the proposed framework provides a theoretical basis for denoising and feature extraction methods that combine multiscale analysis with functional space regularity.

\section{Appendixes}\label{A} 
Motivated by the foundational arguments presented in (\cite{firstcource}, p. 72), we extend this framework to the setting of the LCT.
\subsection{Appendix (I)} 
Let $\{k_n\}$ be a sequence of functions defined on $\mathbb{T}=[0, 2 \pi b]$, satisfying
\begin{enumerate}
\item $\displaystyle \int_{-\pi b}^{\pi b} k_n(t)\,dt = 1,\quad \forall n$,
\item There exists $M<\infty$ such that $\displaystyle \int_{-\pi b}^{\pi b} |k_n(t)|\,dt \le M,\quad \forall n\ge1$,
\item For every $\delta>0$, $\displaystyle \int_{\delta\le |t|\le\pi b} |k_n(t)|\,dt \to 0$ as $n\to\infty$.
\end{enumerate}
Then, if $f\in C(\mathbb{T})$, the $k_n * f$ converges to $f$ uniformly on $\mathbb{T}$.

\begin{proof}
The convolution of $f$ and  $k_n$ is defined as
\begin{equation}
(f * k_n)(z)
= \int_{-\pi b}^{\pi b} f(z-t)\,k_n(t)\,dt.    
\end{equation}

This implies that 
\begin{eqnarray}
(f * k_n)(z) - f(z)
&=&  \int_{-\pi b}^{\pi b} f(z-t)\,k_n(t)\,dt - f(z) \notag\\
&=& \int_{-\pi b}^{\pi b} f(z-t)\,k_n(t)\,dt 
   - f(z)\int_{-\pi b}^{\pi b} k_n(t)\,dt \notag \\
&=& \int_{-\pi b}^{\pi b} \Big[ f(z-t) - f(z)\Big] k_n(t)\,dt.
\end{eqnarray}
Therefore,
\begin{equation}
\left| (f * k_{n}-f)(z) \right|
\le \int_{-\pi b}^{\pi b} 
\left| f(z-t)  - f(z) \right|\, |k_n(t)| \, dt.  \label{eq7.3}  
\end{equation}

Since  $ f \in C(\mathbb{T})$, it means $f$ is continuous on a closed interval, this implies $ f$ is  bounded on $\mathbb{T}$. So, \eqref{eq7.3} can be written as
\begin{eqnarray*}
&& \le \int_{-\delta}^{\delta}
\left| f(z-t) - f(z) \right|
|k_n(t)| \, dt
\\
&&+\;\int_{\delta \leq |t| \leq \pi b}
\left| f(z-t) - f(z) \right|
|k_n(t)| \, dt.  \\
&&\le \ \epsilon \int_{-\delta}^{\delta} |k_n(t)|\, dt
\;+\;
\|f\|_{\infty} \int_{\delta \le |t| \le \pi b} |k_n(t)|\, dt \rightarrow 0, \text{when} ~~n \to \infty.
\end{eqnarray*} 
Thus,
\begin{equation*}
f * k_n \longrightarrow f \quad \text{uniformly on } \mathbb{T}.
\end{equation*} 
\end{proof} 
\subsection{Appendix (II)}
In our case the function $ K_{N, A}(t)
= \frac{1}{2\pi Nb} \left( \frac{\sin\left(\frac{N t}{2b}\right)} {\sin\left(\frac{t}{2b}\right)}
\right)^{2} $ which is positive $K_{N, A}(t) \ge 0$ for every $t$. Therefore,
\begin{enumerate}
\item We are using here Dirichlet kernel identity to solve the integral
\begin{eqnarray}
\int_{-\pi b}^{\pi b} K_{N,A}(t)\,dt
&=& \int_{-\pi b}^{\pi b} \frac{1}{2 \pi Nb} \left( \frac{\sin\left(\frac{N t}{2b}\right)} {\sin\left(\frac{t}{2b}\right)}
\right)^{2} \,dt \notag \\
&=& \frac{1}{2\pi N} \int_{-\pi}^{\pi} \left( \frac{\sin\left(\frac{N t}{2}\right)} {\sin\left(\frac{t}{2}\right)}
\right)^{2} \,dt
= 1.
\end{eqnarray}
\item Fix $\delta > 0$, let $\delta \le |t| \le b \pi$. Since
\[
\sin^{2}\!\left(\frac{t}{2b}\right) \ge \sin^{2}\!\left(\frac{\delta}{2}\right) = C_{\delta} > 0,
\]
we get
\begin{equation}
K_{N, A}(t) \le \frac{\sin^{2}\!\left(\frac{N t}{2b}\right)}{N C_{\delta}}.
\end{equation}
\item  Consider
\begin{eqnarray}
\int_{\delta \le |t| \le b \pi} |K_{N, A}(t)|\, dt
&=& \frac{1}{2\pi Nb} \int_{\delta \le |t| \le \pi b}
\frac{\sin^{2}\!\left(\frac{N t}{2b}\right)}{\sin^{2}\!\left(\frac{t}{2b}\right)}\, dt  \notag \\ 
&\le& \frac{1}{2\pi Nb} \cdot \frac{1}{C_{\delta}}
\int_{\delta \le |t| \le \pi b} 
\sin^{2}\!\left(\frac{N t}{2b}\right)\, dt. \notag \\ 
&\le& \frac{1}{2\pi Nb} \frac{2\pi }{C_{\delta}}
\longrightarrow 0 \quad \text{as } N \to \infty.    
\end{eqnarray}
\end{enumerate}
Thus $\sigma_N$ satisfies the required properties which were defined above.
Consequently, we conclude that whenever $f \in C(\mathbb{T})$, then
\begin{equation*}
 (f * K_{N, A})(t) \longrightarrow f(t)
\quad\text{uniformly on }\mathbb{T}.   
\end{equation*}

{\bf Data Availability:} The manuscript has no 
associated data.\\ \\
{\bf Declarations:\\
Conflict of interest:} No potential conflict of interest was reported by the authors.

\end{document}